\documentclass[12pt]{amsart}

\usepackage{mathtools}
\mathtoolsset{showonlyrefs} 

\usepackage{xcolor}
\usepackage{amssymb}
\usepackage{enumitem}
\usepackage[margin=1in]{geometry}
\usepackage[utf8]{inputenc}
\usepackage[cyr]{aeguill}
\usepackage[pdfdisplaydoctitle=true,
            colorlinks=true,
            urlcolor=blue,
            citecolor=blue,
            linkcolor=blue,
            pdfstartview=FitH,
            pdfpagemode= UseNone,
            bookmarksnumbered=true]{hyperref}
\usepackage{todonotes}
\usepackage[all]{xy}
\usepackage{stmaryrd}

\usepackage[draft]{pdfcomment}

\usepackage[subrefformat=parens]{subcaption}
\newtheorem{theorem}{Theorem}[section]

\newtheorem{corollary}[theorem]{Corollary}
\newtheorem{lemma}[theorem]{Lemma}

\newtheorem{proposition}[theorem]{Proposition}
\theoremstyle{definition}
\newtheorem{definition}[theorem]{Definition}

\newtheorem{example}[theorem]{Example}
\newtheorem{openquestion}[theorem]{Open Question}

\newtheorem{remark}[theorem]{Remark}

\DeclareMathOperator{\dist}{dist}

\newcommand{\bN}{\mathbb N}

\newcommand{\cI}{\mathcal I}

\newcommand{\R}{\mathbb R}
\newcommand{\N}{\mathbb N}

\def\io{\iota}

\def\Ga{\Gamma}

\def\i{^{-1}}

\def\R{{\mathbb R}}

\def\exp{\operatorname{exp}}

\let\on=\operatorname

\def\dif{\mathrm{d}}

\allowdisplaybreaks
\title[A sandbox for infinite dimensional geometry]{A sandbox for infinite dimensional Riemannian geometry}

\date{\today}

\author{Sylvain Arguillere, Martin Bauer, Sadashige Ishida, and Peter W. Michor}
\begin{document}
\begin{abstract}
Many phenomena that distinguish infinite-dimensional Riemannian geometry from the finite-dimensional theory are known only through technically involved examples spread across different settings. This article presents a simple sandbox in which these phenomena can be studied in a unified manner. Inspired by a Riemannian metric introduced by Magnani and Tiberio, we introduce a family of diagonal Sobolev metrics on Sobolev sequence spaces. This family is sufficiently general to model different behaviors of geodesics, geodesic distance, and curvature. The central motivation of this article is not the study of a particular geometry tied to a specific application but the introduction of a simple framework for investigating these phenomena, making their relations to one another transparent.
\end{abstract}
\maketitle
\setcounter{tocdepth}{1}
\tableofcontents

\section{Introduction}
\subsection*{Motivation and Background:} 
This article concerns the demonstration of various phenomena of infinite-dimensional Riemannian geometry in a unified framework. Classical results in Riemannian geometry are traditionally obtained in a finite-dimensional setting. The need to consider this field beyond the finite-dimensional world can, however, be traced back to its very origins. Already in his Habilitation lecture from 1854, Bernhard Riemann envisioned potential applications of his theory that would require such a setting~\cite{Riemann1868}\footnote{To be precise, the translation of his statement reads “There are, however, also manifolds in which specifying a point requires, instead of a finite number of determinations of magnitude, either an infinite sequence or a continuous manifold of such determinations. Examples of such manifolds are the possible choices of a function on a given domain and the possible shapes of a spatial figure, and so on.”~\cite[p. 137-138]{Riemann1868}}. 

In the infinite-dimensional setting, one has to distinguish between strong Riemannian metrics, which induce the original topology on each tangent space, and weak Riemannian metrics, which may induce a strictly weaker topology~\cite{schmeding2022introduction}. Early studies of infinite-dimensional Riemannian geometry mostly considered strong Riemannian metrics, as summarized in the classic textbook by Lang~\cite{lang2012differential}. Over the past decades, there has been a growing interest in obtaining a better understanding of weak Riemannian geometry. These investigations have been fueled by the appearance of weak Riemannian metrics in several applications. Examples include Arnold's geometric description of fluid dynamics~\cite{ArnoldKhesin2021}, where the corresponding Riemannian metric is of $L^2$-type, the class of elastic Riemannian $H^1$-type metrics used in shape analysis of curves and surfaces~\cite{srivastava2010shape,bauer2014overview,bauer2024elastic}, Otto's (formal) Riemannian metric~\cite{otto2001geometry}, which underlies the dynamic (Riemannian) description of optimal transport, or the Fisher-Rao metric in information geometry~\cite{ay2017information}. 

In the infinite-dimensional setting, many of the classical results of finite-dimensional Riemannian geometry cease to hold. Arguably the most famous example is the Hopf--Rinow theorem, which fails even for strong Riemannian metrics, as Atkin and Ekeland demonstrated in a series of papers~\cite{atkin1975hopf,atkin1997geodesic,ekeland1978hopf}. For weak Riemannian metrics, a plethora of additional, purely infinite-dimensional phenomena may arise. Some of the most striking are the following.
\begin{itemize}
    \item The induced geodesic distance may be degenerate or may even vanish identically on the whole space. This was first observed by Eliashberg and Polterovich~\cite{eliashberg1993bi} for the $L^p$-version of Hofer's metric on the group of Hamiltonian diffeomorphisms, and later by Michor and Mumford~\cite{michor2005vanishing} for $L^2$-metrics on diffeomorphism groups and on shape spaces of curves and surfaces. See also~\cite{bauer2020vanishing,jerrard2019vanishing,bauer2012vanishing,magnani2020remark}.
    \item A strictly weak Riemannian metric fails to be a bijection from the tangent to the cotangent bundle. As a consequence the Christoffel symbols and the geodesic equation may fail to exist~\cite{bauer2014homogeneous}, and even when the exponential map exists, it may fail to be a local $C^1$-diffeomorphism~\cite{constantinKolev2002}.
    \item For weak Riemannian metrics with a smooth exponential map, another question is whether the derivative of the exponential map is a Fredholm operator. This property, which is connected to the existence of conjugate points, has been studied in great detail by Misio{\l}ek, Preston, Drivas and others in the context of geometric fluid dynamics~\cite{ebinMisiolekPreston2006,misiolek2010fredholm,drivas2022conjugate}. See also the work of Misio{\l}ek on the loop space~\cite{misiolek1999exponential}.
    \item The sectional curvature may be unbounded on the set of two-planes in a single tangent space. Michor and Mumford conjectured that this behavior is related to the vanishing of geodesic distance described above~\cite{michor2005vanishing,magnani2025michor}.
    \item The Riemannian length and energy functionals may have no local minimizers among curves joining distinct endpoints~\cite{bruveris2013energy}. As we will see below in Example~\ref{ex:2}, this phenomenon can even persist when the geodesic distance is non-vanishing.
    \item On a complete finite-dimensional Riemannian manifold, the fixed-endpoint energy satisfies the Palais--Smale condition~\cite{palais1963morse}. In infinite dimensions, this condition can fail even for a complete manifold. This has been recently shown to be of importance to establish  Lyusternik-Fet type results on periodic geodesics in infinite dimensions~\cite{bauer2026periodic}. 
\end{itemize}

\subsection*{Contributions:}
Recently, Magnani and Tiberio~\cite{magnani2020remark} found a particularly easy example of a geometry exhibiting vanishing geodesic distance, namely a Riemannian metric on the space  $\ell^2$ of square summable sequences. 
Starting from their example, we extend this Riemannian metric to a family of metrics that allows us to model and study different behaviors of geodesics, geodesic distance, and curvature. We want to emphasize here that our aim goes beyond the study of a particular geometry motivated by a specific application. Instead, we view the main contribution of this article as introducing a simple, unified framework for investigating these phenomena of infinite-dimensional Riemannian geometry and their relations to one another. 

To this end, we consider the Sobolev sequence spaces $\mathfrak h^s\subset\ell^2$~\cite{ghosal2017Bayesian, vuillermot2025Sobolev, vuillermot2025Orlicz-Sobolev}, also known as Hilbert scale spaces~\cite{dominguez2011hilbert}, which we introduce in detail in Section~\ref{sec:sequence_spaces}. We view each of these infinite-dimensional Hilbert spaces as a manifold and equip it with the following family of diagonal Sobolev metrics
\begin{equation*}
 g_x(u,v) \coloneqq e^{f(\|x\|^2)} \sum_i m_i u_i v_i,
 \qquad x\in\mathfrak h^s,\quad u,v\in T_x\mathfrak h^s=\mathfrak h^s,
\end{equation*}
where $m\colon\bN_{\geq 1}\to(0,\infty)$ is a fixed weight sequence and $f\in C^\infty(\mathbb R_{\geq 0},\mathbb R)$ is a smooth function.

We study this particular class of metrics for three reasons. First, it includes the metric of Magnani and Tiberio as the special case corresponding to $m_i=1/i^4$ and $f(r)=-r$. Second, it can be viewed as a simplified, discrete analogue of the class of right-invariant Sobolev metrics that arise in the aforementioned applications in geometric hydrodynamics and shape analysis. Third, this class is rich enough to capture many of the phenomena of infinite-dimensional Riemannian geometry, which is the main motivation of the present study. 

Our first main result, Theorem~\ref{thm:riemannian:vanishing}, shows that the geodesic distance vanishes identically if and only if both $\inf_i m_i=0$ and $\inf_{r\geq 0}e^{f(r)}=0$. In all other cases, the distance separates points.
Thereby this result demonstrates that the above class of metrics exhibits both degenerate and nondegenerate geodesic distance. 
To investigate Michor and Mumford's conjecture on vanishing geodesic distance and curvature in the context of these geometries, we then characterize in Theorem~\ref{th:sectional_curvature_formula} when the sectional curvature is unbounded at a given tangent space. Together, these results show that, for these geometries whenever sectional curvature is defined, vanishing geodesic distance indeed implies that sectional curvature is unbounded above at some point. The converse, however, fails. 

A second series of results concerns the existence of minimizing geodesics. The main result in this part, Theorem~\ref{thm:nominimizers}, shows that while unbounded positive curvature does not imply vanishing geodesic distance, it does imply another form of ill behavior of the Riemannian energy, namely the nonexistence of locally minimizing geodesics through such points. Subsequently, in Section~\ref{sec:compl}, we study completeness properties for our class of metrics. Our results include recasting Grossman's ellipsoid example \cite{grossman1965hilbert} of the failure of the Hopf--Rinow theorem in the present setting, cf. Theorem~\ref{th:breaking_of_Hopf_Rinow}, and establishing sufficient conditions for metric and geodesic completeness, cf. Theorems~\ref{th:metric completeness} and~\ref{th:geodesic_completeness}. Finally, in Section~\ref{sec:palais} we study whether the Riemannian Energy functional satisfies the Palais-Smale condition.

We finish the introduction by presenting examples of geometries that demonstrate various aspects of our results. In the first example, we will observe a surprising phenomenon of infinite-dimensional geometry. Namely, we will construct a metric, such that the exponential map is a diffeomorphism on a suitably chosen $\ell^2$-ball, but the geodesic distance still vanishes identically, thereby exemplifying the incompatibility of the induced distance topology with the original manifold topology. In the context of right-invariant Sobolev metrics, similar behavior has been observed for the $H^{\frac12}$-metric in the work of Escher and Kolev~\cite{escherKolev2014} and Bauer, Bruveris, and Michor~\cite{bauer2013geodesic}.

\begin{example}[Vanishing geodesic distance, but the exponential map is locally a diffeomorphism]
In our first example, we choose $m_i=\frac{1}{i^2}$ and let $f\colon\mathbb R_{\geq 0}\to\mathbb R$ be a smooth function such that $f(r)=0$ for $r\in[0,\frac12]$ and $f(r)=1-r$ for $r\geq 1$. We first observe that on $B_{\frac12}(0)$, the $\ell^2$-ball of radius $\frac12$ around the zero sequence, the metric is flat and geodesics within the ball are straight lines. This immediately gives the stated property of the exponential map. It turns out, however, that no nonconstant segment of any of these geodesics realizes the geodesic distance, since this distance vanishes identically by Theorem~\ref{thm:riemannian:vanishing}; here we use 
that $\inf_{i\geq 1} m_i= 0$ and $\inf_{r\in\mathbb R_{\geq 0}} e^{f(r)}= 0$. 
Consequently, any two distinct points within the ball can be joined by arbitrarily short paths that leave the ball, demonstrating the incompatibility of the two topologies. We furthermore, note that by Theorem~\ref{th:sectional_curvature_formula}
the sectional curvature is unbounded from above for any $x$, such that $\|x\|\geq 1$.
\end{example}
In the next example, we observe that unbounded sectional curvature and the nonexistence of local minimizers can persist even when the geodesic distance is non-degenerate.
\begin{example}[Positive geodesic distance, but no local minimizers of the geodesic distance]\label{ex:2}
In our second example, we choose the same weight sequence, $m_i=\frac{1}{i^2}$, but we let $f(r)=e^{-r}$. By Theorem~\ref{thm:riemannian:vanishing}, the geodesic distance of the metric is non-degenerate since $\inf_{r\in\mathbb R_{\geq 0}} e^{e^{-r}}=1\neq 0$. Note that the non-degeneracy of this metric can also be seen directly, as the geodesic distance is bounded below by the flat weighted distance $\on{dist}(x,y)=\left(\sum_i m_i(x_i-y_i)^2\right)^{1/2}$. Nevertheless, since $f'(r)<0$ and $\inf_{i\geq 1} m_i=0$, the sectional curvature is unbounded above on each tangent space, cf.~Theorem~\ref{th:sectional_curvature_formula}, and there are no local minimizers of the energy functional between distinct endpoints, cf.~Theorem~\ref{thm:nominimizers}.
\end{example}
Finally we present an example of a metric on the limit space $\mathfrak h^{\infty}$, that admits a smooth Levi-Civita connection (geodesic equation, resp.), but whose geodesic equation has no local solution for some rapidly decreasing initial data thereby demonstrating the well-known phenomenon that smooth vector fields on Fréchet spaces can lack integral curves.
\begin{example}[Smooth Levi-Civita connection, but no local solutions to the geodesic equation]
In our last example, we again choose the weight sequence $m_i=\frac{1}{i^2}$ and let $f(r)=r$, so that the conformal factor is $e^r$. By Theorem~\ref{thm:riemannian:vanishing}, the geodesic distance of the metric is non-degenerate since $\inf_{r\in\mathbb R_{\geq 0}} e^r=1\neq 0$. Furthermore, since $f'(r)>0$ and $\inf_{i\geq 1} m_i=0$, the sectional curvature is unbounded below on each tangent space, cf.~Theorem~\ref{th:sectional_curvature_formula}. By Proposition~\ref{prop:non local existence on h infty}, there are initial data in $\mathfrak h^{\infty}\times\mathfrak h^{\infty}$ for which the geodesic equation admits no local $C^2$ solution in $\mathfrak h^{\infty}$.
\end{example}

\subsection*{Acknowledgement}
MB was partially supported by NSF through grants 2426549  and 2526630 and by the Binational Science Foundation (BSF). SI was partially supported by  JSPS Overseas Research Fellowship and ERC Consolidator Grant 101045083 \emph{CoDiNA} funded by the European Research Council.

We thank the participants of the 2026 edition of the workshop "Math en plain air" for useful comments and remarks. In particular, we are grateful to Boris Khesin, who suggested the name for our manuscript. 

\subsection*{Statement on AI usage}
The authors acknowledge the use of ChatGPT (GPT-5.5) in developing the proof of Proposition~\ref{prop:non local existence on h infty}. Elsewhere in the article, AI was used solely for proofreading. In the course of this process, several minor gaps were identified, which were subsequently corrected by the authors, who take full responsibility for the mathematical content and correctness of the results and the proofs in this article.

\section{Riemannian metrics on spaces of sequences}\label{sec:sequence_spaces}
In this Section we will introduce the class of geometries, which will be studied throughout the remainder of the article: (infinite-dimensional) Sobolev sequence spaces equipped  with  diagonally flat Sobolev Riemannian metrics. 
\subsection{Sobolev Sequence Spaces}
 We start by introducing the space $\ell^2$ of all square summable sequences, i.e.,
 \begin{equation}
 \ell^2:=\left\{a: \bN_{\geq 1}\to (-\infty,\infty): \sum_{i=1}^{\infty} a_i^2<\infty\right\}\;.
 \end{equation}
For a pair of sequences  $a,b\in \ell^2$, we will write $ab$ for the sequence $\{a_ib_i\}_i$ and we will write $a^{-1}$ for the sequence $\{\frac{1}{a_i}\}_i$ whenever it is defined. Next we consider the discrete analogue of Sobolev spaces; the family of Sobolev sequence~\cite{ghosal2017Bayesian, vuillermot2025Sobolev, vuillermot2025Orlicz-Sobolev} or Hilbert scale spaces~\cite{dominguez2011hilbert}, which we will denote by $\mathfrak h^s$. Therefore we consider the inner product \begin{align}
    \langle u,v \rangle_{\mathfrak h^s} \coloneqq \sum_{i=1}^\infty (1+|i|^2)^{s} u_i v_i
\end{align}
and the corresponding norm $\|u\|_{\mathfrak h^s}=\langle u,u\rangle_{\mathfrak h^s}^{1/2}$.
This allows us to define the space $\mathfrak h^s$ with $s\geq0$ via
\begin{align}
    \mathfrak h^s\coloneqq\{u\in \ell^2: \|u\|_{\mathfrak h^s}< \infty \}.
\end{align}
For negative $s$ we can define the corresponding $\mathfrak h^s$ space via duality.
Throughout the article, we write  $\| \cdot \|$ and $\langle\cdot, \cdot\rangle$ for $\| \cdot \|_{\ell^2}:=\| \cdot \|_{\mathfrak h^0}$ and $\langle\cdot, \cdot\rangle_{\ell^2}:=\langle\cdot, \cdot\rangle_{\mathfrak h^0}$ respectively. 
\begin{remark}
    Observe that, for $s\geq 0$, $u\in \mathfrak h^s$ if and only if $\sum_i |i|^{2s} u_i^2<\infty$ since $(1+|i|^2)^{s}\approx |i|^{2s}$ for $i\geq 1$ and any $s\in \R$. Explicitly, take $c_s=\min\{1,2^s\}$ and $C_s=\max\{1,2^s\}$. Then we 
    have $c_s|i|^{2s}\leq(1+|i|^2)^{s}\leq C_s|i|^{2s}$, and the equality holds iff $s=0$. Hence, one could define the spaces $\mathfrak h^s$ alternatively with respect to the equivalent inner product $$\langle u,v\rangle_{\dot {\mathfrak h}^s}=\sum_i i^{2s}u_i v_i.$$ This observation allows us to characterize $\mathfrak h^s$ via
\begin{align}
    \mathfrak h^s=\{x  \mid \cI^s x \in \ell^2 \}
\end{align}
where $\cI^s$ is the sequence $\{i^s\}_i$, so that $\cI^s x$ is the sequence $\{i^s x_i\}_i$. 
\end{remark}
Finally, we also consider the space $\mathfrak h^{\infty}$, the intersection of all $\mathfrak h^s$ spaces for $s\geq 0$, which is identical with the space of all rapidly decreasing sequences $\mathfrak{s}$, i.e., $$ \mathfrak h^{\infty}=\mathfrak{s}=\{x\in \R^\N \text{ s.t. } \sup_{i\geq 1} |i|^n |x_i|<\infty \; \forall n\in \N \}.$$
Note, that this space  is only a Fr\'echet space but not a Hilbert or Banach space. This is in contrast to the spaces $\mathfrak h^s$ for finite $s$, which are all Hilbert spaces with the canonical inner product $\langle \cdot, \cdot \rangle_{\frak h^s}$.

\noindent\textbf{Convention.} For simplicity, we sometimes replace $\|\cdot\|_{\frak h^s}$ by the equivalent norm $\|\cdot\|_{\dot{\frak h}^s}$ in computations and proofs, without explicitly stating so. We still denote it by $\|\cdot\|_{\frak h^s}$. This affects only the values of some constants in the proofs. Since the two norms are equivalent, none of the results depend on this choice.

\subsection{Weak and Strong Riemannian Metrics on Sobolev Sequence Spaces}
Next, we introduce the family of metrics that will be studied throughout the rest of the article.

As explained in the previous section, the spaces $\mathfrak h^s$ are Hilbert spaces. Hence, when regarded as infinite-dimensional Hilbert manifolds, their tangent spaces can naturally be identified with $\mathfrak h^s$ itself. An analogous statement holds in the Fréchet setting for $\mathfrak h^{\infty}$. 
\begin{definition}[Diagonal Sobolev metrics]
Let   $m\colon\bN_{\geq 1}\to(0,\infty)$  a fixed weight sequence and $f\in C^{\infty}(\mathbb R_{\geq 0},\mathbb R)$ a smooth function. The class of diagonal Sobolev metrics on $\frak h^s$ is given by
 \begin{equation}\label{eq:metric:g}
 g_x(u,v)=e^{f(\|x\|^2)} \sum_i m_i u_i v_i
 \coloneqq  
 e^{f(\|x\|^2)} \langle m u, v\rangle
,
 \qquad
 \quad
 x\in \frak h^s,\quad u,v\in T_x\frak h^s=\frak h^s.
 \end{equation}
\end{definition}
We note, that $g$ might not be defined for all $x\in \frak h^s$ and $u,v\in T_x \frak h^s$ and thus it might not define a Riemannian metric thereon. We give the exact conditions under which it induces a well-defined Riemannian metric in the following lemma. Therefore, we first recall that, in the infinite-dimensional setting, one distinguishes between two types of Riemannian metrics: weak and strong Riemannian metrics. Strong Riemannian metrics induce on each tangent space the topology of the underlying model space, whereas weak Riemannian metrics may induce a strictly weaker topology.

\begin{lemma}\label{lem:weak_strong_conditions}
Let $s\geq 0$, let $m\colon\bN_{\geq 1}\to(0,\infty)$,  let $f\in C^{\infty}(\mathbb R_{\geq 0},\mathbb R)$ and let $g$ be as  defined in~\eqref{eq:metric:g}. We have:
\begin{enumerate}
\item \label{item:weakmetric}The bilinear form $g$ is a weak Riemannian metric on $\mathfrak h^s$ if and only if $$\sup_{i\geq 1} m_i/i^{2s}<\infty.$$ 

\item  \label{item:strongmetric}The bilinear form $g$ is a strong Riemannian metric on $\mathfrak h^s$ if and only if $$\sup_{i\geq 1} m_i/i^{2s}<\infty \text{ and } \sup_{i\geq 1} i^{2s}/m_i<\infty$$.

\item If $g$ defines a  Riemannian metric on $\mathfrak h^s$ for some $s\ge 0$, then it is a Riemannian metric on $\mathfrak h^{s'}$ for any $s'\geq s$. 
\item The bilinear form $g$ is a weak Riemannian metric on $\mathfrak h^{\infty}$ if and only if $m$ grows at most polynomially. 
\end{enumerate}
\end{lemma}
\begin{remark}[Expressing decay conditions in Landau notation]\label{rmk:Landau}
Note that the condition $\sup_{i\geq 1} m_i/i^{2s}<\infty$ for a weak metric can be written in the Landau notation via $m\in O(i^{2s})$, and the condition $\sup_{i\geq 1} m_i/i^{2s}<\infty$ and $\sup_{i\geq 1} i^{2s}/m_i<\infty$ is often denoted as $m\asymp i^{2s}$. This is equivalent to the existence of constants $c_m=\inf_i \frac{m_i}{i^{2s}}>0$ and $C_m=\sup_i\frac{m_i}{i^{2s}}<\infty$ so that $c_m i^{2s}\leq m_i \leq C_m i^{2s}$ for all $i$.
\end{remark}

 \begin{proof}[Proof of~Lemma~\ref{lem:weak_strong_conditions}]
We first note that $g$ depends smoothly on $x$, since the map $x \mapsto \|x\|^2$ is smooth and $f$ is assumed to be smooth. Since, for each fixed $x$, the map $g_x$ is an inner product on its domain of definition, it remains only to show that $g_x(u,u)$ is finite for all $u \in T_x\mathfrak h^s$ in order to conclude item~\eqref{item:weakmetric}.  Assume first that $C\coloneqq \sup_i m_i/i^{2s}<\infty$. Then
\begin{align}
g_x(u,u)= e^{f(\|x\|^2)}\sum_{i=1}^{\infty}m_i u_i u_i\leq C e^{f(\|x\|^2)} \sum_{i=1}^{\infty} i^{2s} u_i u_i\leq C e^{f(\|x\|^2)}\|u\|^2_{\frak h^s}<\infty\;.
\end{align}
Assume now that $\sup_i m_i/i^{2s}=\infty$. We need to show, that there exists $u\in \frak h^s$, such that $g_x(u,u)$ is infinite. Therefore we take a subsequence $i_k$ such that $m_{i_k}/{i_k}^{2s}\geq k$ for any $k$. We then define a sequence $u$ via
\begin{align}
     u_i=\left\{
\begin{array}{ll}
 \frac{1}{i_k^{s}k}& \text{ if $i=i_k$} \\
0 & \, \textrm{otherwise} \\
\end{array}
\right.
 \end{align}
Then $u\in \mathfrak h^s$ as
\begin{align}
    \| u\|_{\mathfrak h^s}^2
    =\sum_{i}i^{2s}u_i^2
    =\sum_{k} i_k^{2s} i_k^{-2s} k^{-2}=\sum_k k^{-2}< \infty.
\end{align}
but 
\begin{align}
g_x(u,u)= e^{f(\|x\|^2)}\sum_{k=1}^{\infty} \frac{m_{i_k}}{k^2i_k^{2s}}\geq 
e^{f(\|x\|^2)}\sum_{k=1}^{\infty} \frac{k}{k^2}=\infty.
\end{align}
For item~\eqref{item:strongmetric} it remains to verify that the topology induced by $g$ is equivalent to the $\frak h^s$-topology. Alternatively we  can show the surjectivity of the flat map $\flat\colon \frak{h}^s\to  \frak{h}^{-s}$. W.l.o.g. assume that $f(\|x\|)=0$. Then, for any $w\in \frak{h}^{-s}$, we have $\flat(m^{-1}w)=mm^{-1}w=w$. Hence $\flat$ is surjective if and only if $m^{-1}w\in \frak{h}^{s}$ for any $w\in \frak h^{-s}$. It is equivalent to $\sup_i i^{2s}/m_i<\infty$, which can be shown using a similar argument as above, which completes the proof of~\eqref{item:strongmetric}. The proof of the last two items is immediate and will therefore be omitted.
 \end{proof}

\subsection{The Induced Riemannian Length and Energy Functionals}
To define the Energy and Length functionals,  let us first recall the definition of curves in $\mathfrak h^s$ with Sobolev regularity. 

\begin{definition}[Space of $L^2$ and $H^1$ curves in $\mathfrak h^s$]
Let $s \geq 0$. The space $L^2([0,1],\mathfrak h^s)$ is the Hilbert space of
measurable maps $\gamma \colon [0,1] \to \mathfrak h^s$ such that
\[
    \int_0^1 \|\gamma(t)\|_{\mathfrak h^s}^2 \, dt < \infty,
\]
where maps that agree almost everywhere are identified. Since $\mathfrak h^s$ is separable, all usual definitions of measurability coincide.
This allows us to define the Hilbert space $H^1([0,1],\mathfrak h^s)$, which consists of all
$\gamma \in L^2([0,1],\mathfrak h^s)$ for which there exists
$\dot{\gamma} \in L^2([0,1],\mathfrak h^s)$ such that
\[
    \int_0^1
    \langle \gamma(t),p\rangle_{\mathfrak h^s}
    \varphi'(t)\,dt
    =
    -\int_0^1
    \langle \dot{\gamma}(t),p\rangle_{\mathfrak h^s}
    \varphi(t)\,dt
\]
for every $p \in \mathfrak h^s$ and every
$\varphi \in C_c^\infty(0,1)$. The map $\dot{\gamma}$ is called the weak derivative of $\gamma$. Note, that this implies for all $\gamma\in H^1([0,1],\mathfrak h^s)$, that  
\[\int_{t_1}^{t_2}\dot{\gamma}(t)dt=\gamma(t_2)-\gamma(t_1),\qquad \text{ for a.e. }  t_1,t_2\in[0,1].\]
Finally, we set $H^1([0,1],\mathfrak h^\infty)=\cap_{s>0}H^1([0,1],\mathfrak h^s).$ For any finite $s$ the space $H^1([0,1],\mathfrak h^s)$ is a Hilbert space with inner product
\[
    \langle \gamma_1,\gamma_2\rangle_{H^1}
    =
    \int_0^1
    \langle \gamma_1(t),\gamma_2(t)\rangle_{\mathfrak h^s}\,dt
    +
    \int_0^1
    \langle \dot{\gamma}_1(t),\dot{\gamma}_2(t)\rangle_{\mathfrak h^s}\,dt.
\]
\end{definition}

\begin{remark}[Continuity and boundedness of $H^1$-curves]\label{rmk:continuity of H1 curves}
By the Sobolev embedding theorem,  elements of $H^1([0,1],\mathfrak h^s)$ are continuous, and therefore bounded.
\end{remark} 
In the following definition we consider a certain affine subspace of $H^1([0,1],\mathfrak h^s)$, which will be of importance when definining the length and energy functional:
\begin{definition}[Space of $H^1$ curves in $\mathfrak h^s$ with fixed endpoints] \label{H1xy space}We denote
$$
H^1_{x,y}([0,1],\mathfrak h^s)=\lbrace\gamma\in H^1([0,1],\mathfrak h^s),\ \gamma(0)=x,\ \gamma(1)=y\rbrace,\quad x,y\in \mathfrak h^s.
$$
the affine subspace with vector direction the closed Hilbert subspace $H^1_{0,0}([0,1],\mathfrak h^s)$, where $0$ denotes the zero sequence in $\mathfrak h^s$.
\end{definition}


Now, fix $x,\ y$ in $\mathfrak h^s$, with $s$ big enough for $g$ to define a Riemannian metric, that is, $m_i\leq Ci^{2s}$ for some $C>0$ and every integer $i$. Since a curve $\gamma\in H_{x,y}^1([0,1],\mathfrak h^s)$ is bounded by some $A>0$, $\Vert \gamma\Vert^2\leq A^2$. In particular, 
$$g_{\gamma(t)}(\dot\gamma(t),\dot\gamma(t))\leq e^{\max_{[0,A^2]}f}\left<\dot\gamma(t),m\dot{\gamma}(t)\right>\leq C\Vert \dot\gamma\Vert_{\mathfrak h^s}^2.$$
This lets us define the length and energy functional on $H_{x,y}^1([0,1],\mathfrak h^s)$:

\begin{definition}[Riemannian Length and Energy]\label{def:length and energy}
Let $g$ be a Riemannian metric of the form~\eqref{eq:metric:g} on $\mathfrak h^s$ for some $s\in[0,\infty]$. For any $x,y$ in $\mathfrak h^s$, the energy functional is the map
    $$
    E:\gamma\in H_{x,y}^1([0,1],\mathfrak h^s)\longmapsto\frac{1}{2}\int_0^1g_{\gamma(t)}(\dot{\gamma}(t),\dot{\gamma}(t))dt.
    $$
Similarly, the length functional given by
      $$
    L:\gamma\in H_{x,y}^1([0,1],\mathfrak h^s)\longmapsto\int_0^1\sqrt{g_{\gamma(t)}(\dot{\gamma}(t),\dot{\gamma}(t))}dt.
    $$  
\end{definition}
\begin{remark}
    The map $(x,v)\mapsto g_x(v,v)$ is continuous, and all its partial derivatives in $x$ are bounded on bounded sets, and are quadratic in $v$, with an operator norm again bounded when $x$ remains in a bounded set. From there, $E$ is $\mathcal{C}^\infty$ using the same proof as in finite dimensions.
\end{remark}

 \section{The induced geodesic distance}
Similar as in finite dimensions, any Riemannian metric $g$ on an infinite dimensional manifold $\mathcal M$ induces a corresponding geodesic distance function $\on{dist}^g$:

\begin{definition}\label{def:geodesit_distance}
Let $g$ be a Riemannian metric of the form~\eqref{eq:metric:g} on $\mathfrak h^s$ for some $s\in[0,\infty]$.
For $x,y\in  \mathfrak h^s$ the induced geodesic distance is defined via
\begin{equation}
\on{dist}^g(x,y)= \inf_{\gamma\in H_{x,y}^1([0,1],\mathfrak h^s)} L(\gamma)=  \inf_{\gamma} \int_0^1 \sqrt{g_{\gamma}(\partial_t \gamma,\partial_t \gamma)} \dif t ,
\end{equation}
where the infimum is taken over all  \(H^1\) paths in \(\mathfrak h^s\) joining \(x\) to \(y\).
\end{definition}
The map $\on{dist}^g$ always satisfies most of the standard axioms, that are needed from abstract distance functions, e.g., positivity, symmetry and the triangle inequality. If the metric $g$ is strong, then  $\on{dist}^g$ automatically satisfies the one missing condition, namely it is non-degenerate and is thus a true distance function. For weak Riemannian metrics this is, however, not automatically guaranteed, as has been first observed by Eliashberg-Polterovich~\cite{eliashberg1993bi} for the $L^p$ version of Hofer's metric on the group of Hamiltonian diffeomorphisms, and by Michor-Mumford~\cite{michor2005vanishing} for the right-invariant $L^2$-metric on the group of diffeomorphisms, see also~\cite{bauer2020vanishing,magnani2020remark,bauer2012vanishing,jerrard2019vanishing} for further examples. In the following theorem, we obtain a full characterization of degeneracy of the geodesic distance for the class of metrics studied in this article. We emphasize that the arguments pertaining to vanishing geodesic are  based on the article of Magnani-Tiberio~\cite{magnani2020remark}, who obtained a degeneracy result for a weighted $\ell^2$-metric and whose investigation can be viewed as the inspiration for the present article. The proof for the class of metrics studied in this article is an adaption of their original argument with the main difficulty being the projection to the appropriate spheres, as used in the construction of $\gamma_2$.
 \begin{theorem}[Vanishing geodesic distance]
 \label{thm:riemannian:vanishing}
Let $g$ be a Riemannian metric of the form~\eqref{eq:metric:g} on $\mathfrak h^s$ for some $s\in[0,\infty]$. Then the induced geodesic distance on $\mathfrak h^s$
 is non-vanishing if and only if either one of the following holds
 \begin{enumerate}
     \item  \textcolor{black}{$\inf_{i\geq 1} m_i\neq 0;$}\label{assumption1} 
     \item $\inf_{r\in\mathbb R_{\geq 0}} e^{f(r)}\neq 0$. \label{assumption2}
 \end{enumerate}
 \end{theorem}

 \begin{proof}
 We begin with the hardest part of the equivalence: if neither Assumption \ref{assumption1} nor Assumption \ref{assumption2} are satisfied, then the geodesic distance vanishes. This means that we can choose a decreasing subsequence of $\{m_i\}_i$ which converges to $0$, which we relabel as $\{m_i\}_i$ for simplicity. There is also an increasing sequence $(A_n)_{n\geq0},$ of positive real numbers such that $A_n$ converges to $+\infty$ and $e^{f(A_n^2)}$ converges to zero. 
 
Let $\{e_n\}_{n=1}^{\infty}$ denote the canonical Hilbert basis of $\ell^2$ given by
 $e_1=(1,0,0,\ldots)$, $e_2=(0,1,0,\ldots)$ and so on and let $x=(x_i)_i$ and $y=(y_i)_i$ be two arbitrary and distinct elements of
$\mathfrak h^s$.
 We aim to construct paths of length less than $\varepsilon$, that
 connect $x$ to $y$. The idea is to send both $x$ and $y$ to a sphere of radius $A_p$ along a very low cost direction in a way that almost preserves their initial $\ell^2$ distance, then connecting those to points while remaining on the chosen sphere. 
 
For any positive integers $n,p$ with $p$ large enough that $A_p>\max(\Vert x\Vert,\Vert y\Vert)$, we start by connecting $x$ and $y$ to points on the sphere of radius $A_p$ by pushing them along $e_n$, changing a single coordinate. Indeed, for $t \in [0,1]$, define
\begin{align*}
 \gamma_1(t)=  x+t\alpha_{n,p}e_n,&&
 \gamma_3(t)=  y+(1-t) \beta_{n,p}e_n.
\end{align*}
with 
\begin{align*}
\alpha_{n,p}=-x_n+\sqrt{A_p^2+x_n^2-\Vert x\Vert^2},&& \beta_{n,p}=-y_n+\sqrt{A_p^2+y_n^2-\Vert y\Vert^2}
\end{align*}
chosen so that $\Vert\gamma_1(1)\Vert=\Vert x+\alpha_{n,p}e_n\Vert=\Vert\gamma_3(0)\Vert=\Vert y+\beta_{n,p}e_n\Vert=A_p.$

To connect the endpoint of $\gamma_1$ and the starting point of $\gamma_3$, we project the straight segment $\bar \gamma_2$ between them onto the sphere of radius $A_p$, and check that for $p$ large enough, its length can  be made arbitrarily small. Afterwards, by taking $n$ big enough, we can also make the length of $\gamma_1$ and $\gamma_3$ arbitrarily small, no matter the chosen radius $A_p$. 

For this, we define
\begin{align*}
 \bar\gamma_2(t)= (1-t)\gamma_1(1)+t\gamma_3(0),&&
 \gamma_2(t) = A_p\frac{\bar\gamma_2(t)}{\Vert \bar\gamma_2(t)\Vert}.
\end{align*}
 
The concatenation of the three paths $\gamma_1,\gamma_2,\gamma_3$ leads to a path  that connects $x$ to $y$. 

We will show that the length of this path can be made arbitrarily short by choosing $p$, then $n$, sufficiently large. Let us begin with $\gamma_1$ and $\gamma_3.$ We have
 \begin{align*}
 \dot \gamma_1(t)=  \alpha_{n,p} e_n,&&
 \dot \gamma_3(t)=  -\beta_{n,p} e_n.
 \end{align*}
Since $(x_n)_n$ and $(y_n)_n$ both converge to $0$, we see that $\alpha_{n,p}\rightarrow \sqrt{A_p^2-\Vert x\Vert^2}$ and $\beta_{n,p}\rightarrow\sqrt{A_p^2-\Vert y\Vert^2}$ as $n$ goes to infinity. This means that for any fixed $p$, $(\alpha_{n,p})_n$ and $(\beta_{n,p})_n$ are bounded sequences. Moreover, for the chosen $p$, we clearly have $\max(\Vert\gamma_1(t)\Vert,\Vert\gamma_3(t)\Vert)\leq A_p$. Letting $C=\max_{z\in [0,A_p]}e^{f(z^2)/2}$, we get
$$
L(\gamma_1)=\int_0^1\sqrt{\exp(f(\Vert \gamma_1(t)\Vert^2))\alpha_{n,p}^2m_n}\,dt\leq C\sqrt{m_n}\,\vert\alpha_{n,p}\vert\underset{n\rightarrow\infty}{\longrightarrow}0.
$$
The same is obviously true for $L(\gamma_3)$.

Now for $\gamma_2$, its endpoints $\gamma_1(1)$ and $\gamma_3(0)$ are approximately at the same distance as $x$ and $y$. The curve $\gamma_2$ is the projection of the segment between onto the sphere of radius $A_p$, which causes only a bounded distortion. On this sphere, the metric is the restriction of a pre-hilbert norm multiplied by $e^{f(A_p^2)}$, which was explicitly chosen to go to 0. This will allow us to show that $p$ and $n$ can be chosen to make $L(\gamma_2)$ be arbitrarily small as well. The computations involved are conceptually simple, though a bit long.

First, $\Vert\gamma_2(t) \Vert=A_p$ for every $t$, so
$$
L(\gamma_2)=\sqrt{e^{f(A_p^2)}}\int_0^1\sqrt{\left<\dot\gamma_2(t),m\dot\gamma_2(t)\right>}dt.
$$
If we can prove that for any large enough $p$, the map $t\mapsto \left<\dot\gamma_2(t),m\dot\gamma_2(t)\right>$ is bounded independently of $t$ and $n$, we can conclude using that we chose $(A_p)_p$ so that $e^{f(A_p^2)}$ converges to $0$.
Now we have
\begin{align*}
    \dot{\bar\gamma}(t)&=\gamma_3(0)-\gamma_1(1)=y-x+(\beta_{n,p}-\alpha_{n,p})e_n,\\ 
    \dot{\gamma}_2(t)&=A_p\frac{\dot{\bar\gamma}(t)-\frac{\bar\gamma(t)}{\Vert\bar\gamma(t)\Vert}\left<\frac{\bar\gamma(t)}{\Vert\bar\gamma(t)\Vert},\dot{\bar\gamma}(t)\right>}{\Vert \bar\gamma(t)\Vert}.
\end{align*}
Let us start with $\dot{\bar\gamma}(t)$. The triangular inequality gives both
\begin{align}
\Vert\dot{\bar\gamma}(t)\Vert&\leq\Vert y-x\Vert+\vert\beta_{n,p}-\alpha_{n,p}\vert,\\
    \sqrt{\left<\dot{\bar\gamma}(t),m\dot{\bar\gamma}(t)\right>}=\Vert \sqrt{m}\dot{\bar\gamma}\Vert&\leq \Vert \sqrt{m}(y-x)\Vert+\sqrt{m_n}\vert\beta_{n,p}-\alpha_{n,p}\vert.
\end{align}
It is then important to see that $\vert\beta_{n,p}-\alpha_{n,p}\vert$ is bounded independently of $n$ and $p$. Indeed, using $A_p\rightarrow+\infty$, we have
\begin{equation}\label{eq:alphabeta}
    \begin{aligned}
\sup_n\vert\beta_{n,p}-\alpha_{n,p}\vert&\leq\Vert x\Vert+\Vert y\Vert+\sup_n\left\vert\sqrt{A_p^2+y_n^2-\Vert y\Vert^2}-\sqrt{A_p^2+x_n^2-\Vert x\Vert^2}\right\vert\\
&=\Vert x\Vert+\Vert y\Vert+\sup_n\left\vert\frac{-(\Vert y\Vert^2-y_n^2-\Vert x\Vert^2+x_n^2)}{\sqrt{A_p^2+y^2_n-\Vert y\Vert^2}+\sqrt{A_p^2+x_n^2-\Vert x\Vert^2}}\right\vert\\
&\leq\Vert x\Vert+\Vert y\Vert+\frac{4\max(\Vert x\Vert,\Vert y\Vert)^2}{\sqrt{A_p^2-\Vert y\Vert^2}+\sqrt{A_p^2-\Vert x\Vert^2}}.
\end{aligned}
\end{equation}
In particular, both $\Vert\dot{\bar\gamma}(t)\Vert$ and $\Vert \sqrt{m}\dot{\bar\gamma}(t)\Vert$ are bounded independently of $p$ and $n$, say by $B>0$.

Now let us tackle $\Vert\bar\gamma(t)\Vert$ and $\Vert\sqrt{m}\bar\gamma(t)\Vert$. Note that $\Vert\bar\gamma(t)\Vert$ only ever appears as a denominator in $\dot\gamma_2(t)$, hence we require a lower bound instead.
$$
\Vert \bar\gamma(t)\Vert^2=\Vert (1-t)x+ty\Vert^2+2((1-t)\alpha_{n,p}+t\beta_{n,p})((1-t)x_n+ty_n)+((1-t)\alpha_{n,p}+t\beta_{n,p})^2
$$
For $p$ such that $\frac{\max(\Vert x\Vert,\Vert y\Vert)}{A_p}\leq \frac{3}{4}$, letting $n$ go to infinity would let this quantity go to
$$
\Vert (1-t)x+ty\Vert^2+A_p^2\left((1-t)\sqrt{1-\frac{\Vert x\Vert^2}{A_p^2}}+t\sqrt{1-\frac{\Vert y\Vert^2}{A_p^2}}\right)^2\geq \frac{A_p^2}{4}
$$
Hence, for $p$ big enough fixed, and any $n$ big enough, we have $\Vert \bar\gamma(t)\Vert^2\geq\frac{A_p^2}{16}$ and $\frac{A_p^2}{\Vert \bar\gamma(t)\Vert^2}\leq16.$ 

On the other hand,
$$
\begin{aligned}
\Vert\sqrt{m}\bar\gamma(t)\Vert&=\Vert\sqrt{m}((1-t)x+ty+((1-t)\alpha_{n,p}+t\beta_{n,p})e_n)\Vert\leq \Vert\sqrt{m}x\Vert+\Vert\sqrt{m}y\Vert+\sqrt{m_n}(\alpha_{n,p}+\beta_{n,p})\\
&\leq \Vert \sqrt{m}x\Vert+\Vert\sqrt{m}y\Vert+\sqrt{m_1}(2A_p+\Vert x\Vert+\Vert y\Vert),
\end{aligned}
$$
where the last inequality comes from the given values of $\alpha_{n,p}$ and $\beta_{n,p}$. In particular,  we have that the quotient $\frac{\Vert\sqrt{m}\bar\gamma(t)\Vert}{\Vert\bar\gamma(t)\Vert}$ is bounded by a constant, which we still denote $B$ (increasing it if necessary). To summarize, we have a constant $B$ independent of $n, p$ such that, for every $t$, and $p$,
$$
\max\left(\Vert\dot{\bar\gamma}(t)\Vert,\Vert\sqrt{m}\dot{\bar\gamma}(t)\Vert,\frac{A_p}{\Vert\bar\gamma(t)\Vert},\frac{\Vert\sqrt{m}\bar\gamma(t)\Vert}{\Vert\bar\gamma(t)\Vert}\right)\leq B.
$$
Applying this inequality to $\Vert\sqrt{m}\dot\gamma_2(t)\Vert$, and using the Cauchy-Schwartz inequality, we get
$$\begin{aligned}
\Vert\sqrt{m}\dot\gamma_2(t)\Vert&=
\frac{A_p}{\Vert\bar\gamma(t)\Vert}\left\Vert \sqrt{m}\dot{\bar\gamma}(t)-\sqrt{m}\frac{\bar\gamma(t)}{\Vert\bar\gamma(t)\Vert}\left<\frac{\bar\gamma(t)}{\Vert\bar\gamma(t)\Vert},\dot{\bar\gamma}(t)\right>\right\Vert\\
&\leq B\left(\Vert\sqrt{m}\dot{\bar\gamma}(t)\Vert+\frac{\Vert\sqrt{m}\bar\gamma(t)\Vert}{\Vert\bar\gamma(t)\Vert}\Vert\dot{\bar\gamma}(t)\Vert\right)
\\
&\leq B\left(B+B^2\right)
\end{aligned}
$$
Finally, we get that for any $p$ big enough chosen first, and for $n$ big enough, we have
$$
L(\gamma_2)=e^{f(A_p^2)/2}\int_0^1\Vert\sqrt{m}\dot{\gamma}_2(t)\Vert dt\leq (B^2+B^3)e^{f(A_p^2)/2}\underset{p\rightarrow\infty}{\longrightarrow}0.
$$
We can now take $\gamma:[0,1]\rightarrow\mathfrak h^s$ given by
$$
\gamma(t)=\left\lbrace
\begin{aligned}
    &\gamma_1(3t),\ &&\text{if } t\in[0,1/3],\\
    &\gamma_2(3(t-1/3)),&&\text{if } t\in[1/3,2/3],\\
    &\gamma_3(3(t-2/3)),&&\text{if } t\in[2/3,1].
\end{aligned}
\right.
$$
Then, as long as we carefully choose how $p$ and $n$ goes to infinity, we get
$$
L(\gamma)=L(\gamma_1)+L(\gamma_2)+L(\gamma_3)\underset{p,n\rightarrow\infty}{\longrightarrow}0.
$$
Consequently, the geodesic distance between any two points $x$ and $y$ is $0$ as long as $\inf_{i\geq 1}m_i=0$ and $\inf_{a\in\R_{>0}}e^{f(a)}=0$.

It remains to show the non-degeneracy of the distance if either of the assumptions is satisfied.
Let $x\neq y\in\mathfrak h^s$. 

If Assumption~\eqref{assumption1} is valid, then there exists a constant $C_2>0$ such that $m_i>C_2$ for all $i\geq 1$, so that $g_{\tilde x}(u,u)\geq C_2e^{f(\Vert \tilde x \Vert^2)}\Vert u\Vert^2$ for all $\tilde x,u\in \frak h^s$. Fix $R>\max(\Vert x\Vert,\Vert y\Vert)$ and set $c_R:=\min_{z\in[0,R]}e^{f(z^2)/2}>0$. Let $\gamma$ be a curve connecting $x$ to $y$. If $\gamma$ stays in the ball $B(0,R)$ of $\ell^2$, then
\begin{align*}
L(\gamma)\geq\sqrt{C_2}\,c_R\int_0^1\Vert\dot\gamma(t)\Vert dt\geq\sqrt{C_2}\,c_R\,\Vert x-y\Vert.
\end{align*}
If $\gamma$ leaves $B(0,R)$, let $T$ be the first time with $\Vert\gamma(T)\Vert=R$. Since $\frac{d}{dt}\Vert\gamma(t)\Vert\leq\Vert\dot\gamma(t)\Vert$ almost everywhere,
\begin{align*}
L(\gamma)\geq\sqrt{C_2}\int_0^Te^{f(\Vert\gamma(t)\Vert^2)/2}\Vert\dot\gamma(t)\Vert dt\geq\sqrt{C_2}\int_0^Te^{f(\Vert\gamma(t)\Vert^2)/2}\frac{d}{dt}\Vert\gamma(t)\Vert dt=\sqrt{C_2}\int_{\Vert x\Vert}^Re^{f(z^2)/2}dz.
\end{align*}
Both lower bounds are positive and independent of $\gamma$, which implies $\dist_g(x,y)>0$.

Now we assume that Assumption~\ref{assumption2} is satisfied, i.e., there exists a constant $C_3>0$ such that $\exp\circ f\geq C_3$. Since $x\neq y$, there exists $N_0\in\mathbb N$ such that $x_{N_0}\neq y_{N_0}$. For any path $\gamma$ connecting $x$ to $y$, using that the norm of a sequence is bounded from below by the absolute value of each of its entries, we get
\begin{align*}
L(\gamma)&=\int_0^1\sqrt{\exp(f(\Vert\gamma(t)\Vert^2))}\,\Vert m^{1/2}\dot\gamma(t)\Vert dt
\geq\sqrt{C_3m_{N_0}}\int_0^1\vert\dot\gamma_{N_0}(t)\vert dt\\
&\geq\sqrt{C_3m_{N_0}}\,\vert x_{N_0}-y_{N_0}\vert>0,
\end{align*}
which concludes the proof.
\end{proof}

\section{Geodesic Equation and Curvature}

In this section, we investigate conditions for the existence and nonexistence of minimizing curves, both in the local and global sense. To this end, we compute the first and second variation of energy. One of the main difficulties is that weak metrics do not always admit well-defined Levi-Civita connections. However, the energy is still smooth, and with some care, first and second variation of energy can be computed as usual. 
Using this, we will compute the Christoffel symbols, geodesic equations and sectional curvature.


\subsection{Variation of the Energy}
In this section we will compute the differential of the energy functional.  Therefore we first consider the topological dual of the vector direction $H_{0,0}^1([0,1],\mathfrak h^s)$ of its domain. 

First, for any $s$ in $[0,+\infty]$, we denote $\mathfrak h^{-s}$ the topological dual of $\mathfrak h^s$. Such a space is given by all real-valued sequences $p=(p_i)_{i}$ such that $(\frac{p_i}{i^s})_{i\geq1}$ belongs to $\ell^2$. In this case, the duality correspondence is given by
$$
\left(p\vert x\right)_{\mathfrak h^{-s},\mathfrak h^{s}}=\left<p,x\right>=\sum_ip_ix_i,\quad p\in\mathfrak h^{-s},\ x\in\mathfrak h^{s},
$$
where we extended the $\ell^2$ product $\left<\cdot,\cdot\right>$ to $\mathfrak h^{-s}\times\mathfrak h^s$.
\begin{definition}[Dual space of $H^1$-curves]
    We denote $H^{-1}([0,1],\mathfrak h^{-s})$ the topological dual of $H^1_{0,0}([0,1],\mathfrak h^s)$. Any map $p\in L^2([0,1],\mathfrak h^{-s})$, also belongs to $H^{-1}([0,1],\mathfrak h^{-s})$ through
    $$
    (p\vert \gamma)_{H^{-1},H^1}=(p\vert\gamma)_{L^2,L^2}=\int_0^1\left<p(t),{\gamma}(t)\right>dt,\quad \gamma\in H^1_{0,0}([0,1],\mathfrak h^s).
    $$
     Moreover, we can define the distributional derivative $\dot p$ as the element of $H^{-1}([0,1],\mathfrak h^{-s})$ with the duality correspondence
    $$
    (\dot p\vert \gamma)_{H^{-1},H^1}:=-(p\vert\dot\gamma)_{L^2,L^2}=-\int_0^1\left<p(t)\vert\dot{\gamma}(t)\right>dt,\quad \gamma\in H^1_{0,0}([0,1],\mathfrak h^s).
    $$
\end{definition}
\begin{remark}
    Fix an element $\gamma\in L^2([0,1],\mathfrak h^s)$, and a sequence $m$ as that of a Riemannian metric such as that of \eqref{eq:metric:g}. Then a quick computation shows that $m\dot\gamma$ is well-defined, equal to the distributional derivative of $m\gamma\in L^2([0,1],\mathfrak h^{-s})$.
\end{remark}


We will now proceed to compute the first and second degree taylor expension of $E$ around a fixed $\gamma$ in $H_{x,y}^1([0,1],\mathfrak h^s)$.
\begin{proposition}[First and Second Variation of Energy]
 \label{prop:firstvaren}
For $s$ in $[0,+\infty]$, consider a Riemannian metric of the form \eqref{eq:metric:g} on $\mathfrak h^s$. The derivative of the energy $E$ at a non-constant curve $\gamma$ in $H^1_{x,y}([0,1],\mathfrak h^s)$ is given, as an element of $H^{-1}([0,1],\mathfrak h^{-s})$, by
\begin{equation}
    \label{eq:firstvaren} dE_\gamma=-e^{f(\Vert\gamma\Vert^2)}\left(m\ddot{\gamma} +f'(\Vert\gamma\Vert^2)\big(2\left<\gamma,\dot{\gamma}\right>m\dot{\gamma}-\left<\dot\gamma,m\dot{\gamma}\right>\gamma\big)\right).
\end{equation}
A curve $\gamma$ is a critical point of the energy with fixed endpoints if and only if, as an element of $H^{-1},$
\begin{equation}
    \label{eq:criten}
    \frac{d}{dt}(m\dot{\gamma})+f'(\Vert\gamma\Vert^2)(2\left<\gamma,\dot{\gamma}\right>m\dot{\gamma}-\left<\dot\gamma,m\dot{\gamma}\right>\gamma)=0.
\end{equation}
Moreover, the function $t\mapsto g_{\gamma(t)}(\dot\gamma(t),\dot\gamma(t))$ is then constant, equal to some positive number $K$. For such a critical curve $\gamma$, let $\mu$ be a variation in $H^1_{0,0}([0,1],\mathfrak h^s).$ Then
    \begin{equation}
    \label{eq:secondvaren}\begin{aligned}
d^2E_\gamma(\mu,\mu)&=
\int_0^1g_\gamma(\dot\mu,\dot\mu)+4f'(\Vert\gamma\Vert^2)\left<\gamma,\mu\right>g_\gamma(\dot{\gamma},\dot\mu)dt
\\
&+K\int_0^1f'(\Vert\gamma\Vert^2)\Vert \mu\Vert^2+2(f''(\Vert\gamma\Vert^2)+f'(\Vert\gamma\Vert^2)^{2})\left<\gamma,\mu\right>^2dt.\end{aligned}
\end{equation}
\end{proposition}

\begin{remark}
The formula for the second variation is quite unrefined compared to one used in finite dimensional manifolds. However, the computations required to fall back on the usual formulas using Jacobi vector fields are much harder to define rigorously in the case of a weak metric, and unnecessary for what interests us. Therefore, we only give a relatively abstract formula that is well-defined.
\end{remark}


 \begin{proof}
Consider an element $\mu$ in $H_{0,0}^1([0,1],\mathfrak h^s)$, so that $\mu(0)=\mu(1)=0$. Then, take a small real parameter $\epsilon\in [-1,1]$, and consider the variation $\gamma_\epsilon=\gamma+\epsilon\mu$ in $H^1_{x,y}([0,1],\mathfrak h^s)$.

\noindent
\textbf{Setup.} 
First we note, that it is sufficient to prove the result for finite \(s\). For \(s=\infty\), the polynomial growth of \(m\) allows us to choose \(q<\infty\) such that \(m_i\leq C(1+i^2)^q\) and the energy on \(H^1([0,1],\mathfrak h^\infty)\) is simply the restriction of the energy on \(H^1([0,1],\mathfrak h^q)\). Finally, finite-coordinate variations with zero endpoints are dense in \(H^1_{0,0}([0,1],\mathfrak h^q)\). Thus a curve that is critical with respect to \(\mathfrak h^\infty\)-valued variations is also critical at level \(q\), and thus the finite-level result applies.

First, $[0,1]\times[-1,1]=:U\mapsto \gamma(t)+\epsilon\mu(t)$ is continuous, and therefore has compact range. We fix a constant $C>0$ such that for every $(t,\epsilon)$ in $U$, we have both $\Vert \gamma_\epsilon(t)\Vert$, as well as $f$ and its first three derivatives, evaluated at $\Vert \gamma_\epsilon(t)\Vert^2$, be less than $C$.

Let us compute $E(\gamma_\epsilon).$ We have
\begin{align*}
E(\gamma_\epsilon)&=\frac{1}{2}\int_0^1g_{\gamma_\epsilon(t)}(\dot\gamma_\epsilon(t),\dot\gamma_\epsilon(t))dt\\&=\frac{1}{2}\int_0^1e^{f(\Vert \gamma(t)+\epsilon\mu(t)\Vert^2)}\left<\dot\gamma(t)+\epsilon\dot{\mu}(t),m\dot\gamma (t)+\epsilon m\dot{\mu}(t)\right>dt.
\end{align*}
We want to find the second order expansion of $E(\gamma_\epsilon)$, so we start with an expansion in $L^1([0,1])$ of
$$
g_{\gamma_\epsilon(t)}(\dot\gamma_\epsilon(t),\dot\gamma_\epsilon(t))=e^{f(\Vert \gamma(t)+\epsilon\mu(t)\Vert^2)}\left<\dot\gamma(t)+\epsilon\dot{\mu}(t),m\dot\gamma (t)+\epsilon m\dot{\mu}(t)\right>.
$$

We will first expand $h(t,\epsilon):=f(\Vert \gamma(t)+\epsilon\mu(t)\Vert^2)$, then $e^{h(t,\epsilon)}$, and, finally, $$e^{h(t,\epsilon)}\left<\dot\gamma(t)+\epsilon\dot{\mu},m\dot\gamma (t)+\epsilon m\dot{\mu}\right>.$$

\noindent
\textbf{Step 1: Expansion of $h$.} We will omit the $t$ parameter for ease of reading.
\begin{align*}
    h(t,\epsilon)&=f(\Vert \gamma+\epsilon\mu\Vert^2)=f(\Vert \gamma\Vert^2+2\epsilon\left<\gamma,\mu\right>+\epsilon^2\Vert \mu\Vert^2)\\
    &=f(\Vert \gamma\Vert^2)+f'(\Vert \gamma\Vert^2)\big(2\epsilon\left<\gamma,\mu\right>+\epsilon^2\Vert \mu\Vert^2\big)+\frac{1}{2}f''(\Vert \gamma\Vert^2)\big(2\epsilon\left<\gamma,\mu\right>\big)^2+o(\epsilon^2)\\
    &=f(\Vert \gamma\Vert^2)+2\epsilon f'(\Vert \gamma\Vert^2)\left<\gamma,\mu\right>+\epsilon^2\left(f'(\Vert \gamma\Vert^2)\Vert \mu\Vert^2+2f''(\Vert \gamma\Vert^2)\left<\gamma,\mu\right>^2\right)+o(\epsilon^2),
\end{align*}
where $o(\epsilon^2)$ is a function of the form $\epsilon^2\alpha(t,\epsilon)$, with $\max_{t\in[0,1]}\vert \alpha(t,\epsilon)\vert$ goes to $0$ as $\epsilon$ goes to $0$ using Taylor's inequality and the smoothness of $h$.

\noindent
\textbf{Step 2: Expansion of $e^h$.} For ease of reading, we will omit the $t$ parameter and $\Vert \gamma\Vert^2$ when writing $f(\Vert \gamma\Vert^2)$, $f'(\Vert \gamma\Vert^2)$ $f''(\Vert \gamma\Vert^2)$, so that
\begin{align*}
    e^{h(t,\epsilon)}&=\exp\left(f+2\epsilon f'\left<\gamma,\mu\right>+\epsilon^2\left(f'\Vert \mu\Vert^2+2f''\left<\gamma,\mu\right>^2\right)+o(\epsilon^2)\right)\\
    &=e^f\exp\left(2\epsilon f'\left<\gamma,\mu\right>+\epsilon^2\left(f'\Vert \mu\Vert^2+2f''\left<\gamma,\mu\right>^2\right)+o(\epsilon^2)
    \right)\\
    &=e^f\left(
    1+2\epsilon f'\left<\gamma,\mu\right>+\epsilon^2\left(f'\Vert \mu\Vert^2+2f''\left<\gamma,\mu\right>^2\right)+\frac{1}{2}(2\epsilon f'\left<\gamma,\mu\right>)^2
    \right)+o(\epsilon^2)\\
    &=e^f\left(
    1+2\epsilon f'\left<\gamma,\mu\right>+\epsilon^2(f'\Vert \mu\Vert^2+2(f''+f'^2)\left<\gamma,\mu\right>^2)    \right)+o(\epsilon^2).
\end{align*}
Again, the estimate $o(\epsilon^2)$ is uniform in $t$.

\noindent
\textbf{Step 3: Expansion of the integrand.} We keep omitting $t$ and $\Vert \gamma\Vert^2$. We have
$$
\left<\dot\gamma+\epsilon\dot{\mu},m\dot\gamma +\epsilon m\dot{\mu}\right>=\left<\dot\gamma,m\dot\gamma\right>+2\epsilon\left<\dot\gamma,m\dot{\mu}\right>+\epsilon^2\left<\dot{\mu},m\dot{\mu}\right>.
$$
Combining with Step 2, we multiply it by $$e^{h(t,\epsilon)}=e^f\left(
    1+2\epsilon f'\left<\gamma,\mu\right>+\epsilon^2(f'\Vert \mu\Vert^2+2(f''+f'^2)\left<\gamma,\mu\right>^2)\right)$$     to get the $L^1([0,1])$ Taylor expansion of $g_{\gamma_\epsilon(t)}(\dot\gamma_\epsilon(t),\dot\gamma_\epsilon(t))$:
\begin{align*}
    g_{\gamma_\epsilon}(\dot\gamma_\epsilon,\dot\gamma_\epsilon)=&\left<\dot\gamma,m\dot\gamma\right>e^f +2\epsilon \big(\left<\dot\gamma,m\dot{\mu}\right>+f'\left<\dot\gamma,m\dot\gamma\right>\left<\gamma,\mu\right>\big)e^f\\
    &+
    \epsilon^2\big(\left<\dot{\mu},m\dot{\mu}\right>+4f'\left<\gamma,\mu\right>\left<\dot\gamma,m\dot{\mu}\right>+\left<\dot\gamma,m\dot\gamma\right>(f'\Vert \mu\Vert^2+2(f''+f'^2)\left<\gamma,\mu\right>^2)\big)e^f
    \\&+o(\epsilon^2)
\end{align*}
We obtain
\begin{equation}\label{eq:firstvarentemp}\begin{aligned}
dE_\gamma\mu=&\int_0^1\left<\dot\gamma,m\dot{\mu}\right>e^{f(\Vert\gamma\Vert^2)}+f'(\Vert\gamma\Vert^2)\left<\dot\gamma,m\dot\gamma\right>\left<\gamma,\mu\right>e^{f(\Vert\gamma\Vert^2)}dt\\
=&\int_0^1g_\gamma(\dot\gamma,\dot\mu)+f'(\Vert\gamma\Vert^2)\left<\gamma,\mu\right>g(\dot\gamma,\dot\gamma)dt,\end{aligned}
\end{equation}
and
\begin{equation}
    \label{eq:secondvarentemp}\begin{aligned}
d^2E_\gamma(\mu,\mu)=&\int_0^1\big(\left<\dot{\mu},m\dot{\mu}\right>+4f'(\Vert\gamma\Vert^2)\left<\gamma,\mu\right>\left<\dot\gamma,m\dot{\mu}\right>\big)e^{f(\Vert\gamma\Vert^2)}dt\\
+&\int_0^1\big(f'(\Vert\gamma\Vert^2)\Vert \mu\Vert^2+2(f''(\Vert\gamma\Vert^2)+f'^2(\Vert\gamma\Vert^2))\left<\gamma,\mu\right>^2\big)\left<\dot\gamma,m\dot\gamma\right>e^{f(\Vert\gamma\Vert^2)}dt\\
=&\int_0^1g_\gamma(\dot\mu,\dot\mu)+4f'(\Vert\gamma\Vert^2)\left<\gamma,\mu\right>g_\gamma(\dot\gamma,\dot\mu)dt\\
+&\int_0^1\big(f'(\Vert\gamma\Vert^2)\Vert \mu\Vert^2+2(f''(\Vert\gamma\Vert^2)+f'^2(\Vert\gamma\Vert^2))\left<\gamma,\mu\right>^2\big)g_\gamma(\dot\gamma,\dot\gamma)dt,\end{aligned}
\end{equation}

\noindent
\textbf{Step 4. First variation.} We want to interpret $dE_\gamma$ as an element of $H^{-1}([0,1],\mathfrak h^{-s})$. For this, we do an integration by part in Equation \eqref{eq:firstvarentemp} on the term $\left<\dot\gamma,m\dot{\mu}\right>e^{f(\Vert\gamma\Vert^2)}$:
\begin{align*}
\int_0^1\left<\dot\gamma,m\dot{\mu}\right>e^{f(\Vert\gamma\Vert^2)}dt&=\int_0^1\left<e^{f(\Vert\gamma\Vert^2)}m\dot\gamma,\dot{\mu}\right>dt\\
&=-\left(2\left<\dot\gamma,\gamma\right>f'(\Vert\gamma\Vert^2)e^{f(\Vert\gamma\Vert^2)}m\dot{\gamma}+e^{f(\Vert\gamma\Vert^2)}\frac{d}{dt}(m\dot{\gamma}),\mu\right)_{H^{-1},H^1}\\
&=-\left(e^{f(\Vert\gamma\Vert^2)}(m\ddot{\gamma}+2\left<\dot\gamma,\gamma\right>f'(\Vert\gamma\Vert^2)m\dot{\gamma}),\mu
\right)_{H^{-1},H^1}.
\end{align*}
Inserting this result in Equation \eqref{eq:firstvarentemp}, we get that
$$
(dE_\gamma,\mu)_{H^{-1},H^1}=\left(-e^{f(\Vert\gamma\Vert^2)}\left(m\ddot{\gamma}+2\left<\dot\gamma,\gamma\right>f'(\Vert\gamma\Vert^2)m\dot{\gamma})-f'(\Vert\gamma\Vert^2)\left<\dot\gamma,m\dot\gamma\right>\gamma\right),\mu\right)_{H^{-1},H^1}.
$$
We indeed obtain
$$
dE_\gamma=-e^{f(\Vert\gamma\Vert^2)}\left(\frac{d}{dt}(m\dot{\gamma})+f'(\Vert\gamma\Vert^2)\left(2\left<\dot\gamma,\gamma\right>m\dot{\gamma}-\left<\dot\gamma,m\dot\gamma\right>\gamma\right)\right).
$$
This gives the formula for first variation of the energy, and most of the second variation. To complete the proof, we only need to consider those curves that are critical points of the energy. For the rest of the proof, assume that $\gamma$ satisfies $dE_\gamma=0$. 
As element of $H^{-1}$, this means
\begin{equation}\label{eq:criten2}
\frac{d}{dt}(m\dot{\gamma})=-f'(\Vert\gamma\Vert^2)\left(2\left<\dot\gamma,\gamma\right>m\dot{\gamma}-\left<\dot\gamma,m\dot\gamma\right>\gamma\right).
\end{equation}

All that is left is to prove that the real-valued function $K:t\mapsto g_{\gamma(t)}(\dot\gamma(t),\dot\gamma(t))$ is constant. Injecting this constant into Equation \eqref{eq:secondvarentemp} will give the last part of the proof. Formally, this is trivial: applying the usual derivation formulas and using Equation \eqref{eq:criten2} gives $\dot{K}(t)=0$. However, $\dot{\gamma}$ does not admit a weak derivative, which complicates matters. 

\noindent
\textbf{Step 5: Regularity of $t\mapsto m\ddot{\gamma}(t)$ and $t\mapsto\left<\dot{\gamma}(t),\frac{d}{dt}(m\dot{\gamma})(t)\right>$.} Taking the $\mathfrak h^{-s}$ norm in Equation \eqref{eq:criten2}, and using the inequality $\Vert \cdot\Vert_{\mathfrak h^{-s}}\leq \Vert \cdot\Vert\leq \Vert \cdot\Vert_{\mathfrak h^{s}}$ yields, almost everywhere on $[0,1]$,
$$
\Vert \frac{d}{dt}(m\dot{\gamma})\Vert_{\mathfrak h^{-s}}\leq \underset{\text{Bounded}}{\underbrace{3\vert f'(\Vert\gamma\Vert^2)\vert \Vert\gamma\Vert}}\underset{\in L^2([0,1],\mathbb R)}{\underbrace{\Vert\dot\gamma\Vert_{\mathfrak h^s}}}\underset{\in L^2([0,1],\mathbb R)}{\underbrace{\Vert m\dot{\gamma}\Vert_{\mathfrak h^{-s}}}}\in L^1([0,1],\R).
$$
So the $\mathfrak h^{-s}$-valued map $t\mapsto m\dot{\gamma}(t)$ has a well-defined integrable weak derivative. It is therefore bounded in $\mathfrak h^{-s}$. As a result, we actually have the stronger statement
$$
\Vert \frac{d}{dt}(m\dot{\gamma})\Vert_{\mathfrak h^{-s}}\leq \underset{\text{Bounded}}{\underbrace{3\vert f'(\Vert\gamma\Vert^2)\vert \Vert\gamma\Vert\Vert m\dot\gamma\Vert_{\mathfrak h^{-s}}}}\underset{\in L^2([0,1],\mathbb R)}{\underbrace{\Vert \dot{\gamma}\Vert_{\mathfrak h^{s}}}}\in L^2([0,1],\R).
$$
This means that $\frac{d}{dt}(m\dot{\gamma})\in L^2([0,1],\mathfrak h^{-s})$.

\noindent
\textbf{Step 6: Regularity of $t\mapsto \left<\dot{\gamma}(t),m\dot{\gamma}(t)\right>$.} As a result of Step 5, for every integer $i$, $\frac{d}{dt}(m_i\dot{\gamma}_i)\in L^2([0,1],\R)$, so that $\dot\gamma_i=\frac{1}{m_i}m_i\dot{\gamma}_i$ belong to $H^1([0,1],\R)$ and $\ddot{\gamma}_i=\frac{1}{m_i}\frac{d}{dt}(m_i\dot\gamma_i)$. Now for any integer $N$ we have
$$
\frac{d}{dt}\left(\sum_{i=0}^Nm_i\dot{\gamma}_i^2\right)=2\sum_{i=0}^Nm_i\ddot\gamma_i\dot\gamma_i
$$
Moreover, $\sum_{i}m_i\ddot{\gamma}_i\dot{\gamma}_i$ is an absolutely convergent series for almost every $t$, bounded in $N$ and $t$ by the integrable function $\Vert \frac{d}{dt}(m\dot{\gamma})\Vert_{\mathfrak{h}^{-s}}\Vert \dot{\gamma}\Vert_{\mathfrak h^s}$, so it converges in $L^1$ to  $2\sum_{i=0}^\infty m_i\ddot\gamma_i\dot\gamma_i=2\left<\frac{d}{dt}(m\dot{\gamma}),\dot{\gamma}\right>$. We also obviously have the $L^1$ convergence of $\sum_{i}m_i\dot{\gamma}_i^2$ towards $\sum_{i=0}^\infty m_i\dot\gamma_i^2=\left<\dot\gamma,m\dot\gamma\right>$. Hence, we can conclude that $\left<\dot\gamma,m\dot\gamma\right>$ has a weak derivative in $L^1([0,1],\R)$, given by $2\left<\frac{d}{dt}(m\dot{\gamma}),\dot{\gamma}\right>$.

\noindent
\textbf{Step 7: Constant kinetic energy.} The function $K:t\mapsto g_{\gamma(t)}(\dot{\gamma}(t),\dot\gamma(t))=e^{f(\Vert\gamma(t)\Vert^2)}\left<\dot{\gamma}(t),m\dot\gamma(t)\right>$ has a weak derivative as a product of two weakly differentiable real-valued functions, and we can compute this derivative with the usual formulas.
For almost every $t$ in $[0,1]$,
$$
\frac{d}{dt}\left<m\dot\gamma(t),\dot\gamma(t)\right>=2\left<\frac{d}{dt}(m\dot{\gamma})(t),\dot\gamma(t)\right>\underset{\text{eq.}\eqref{eq:criten2}}{=}-2f'(\Vert\gamma\Vert^2) \left<\dot\gamma,\gamma\right>\left<\dot\gamma,m\dot\gamma\right>.
$$
We can therefore compute
\begin{align*}
\dot{K}=\frac{d}{dt}\left(e^{f(\Vert \gamma(t)\Vert^2)}\left<\dot{\gamma}(t),m\dot{\gamma}(t)\right>\right)=e^{f(\Vert \gamma(t)\Vert^2)}\left(2f'(\Vert\gamma\Vert^2)\left<\dot\gamma,\gamma\right>\left<\dot\gamma,m\dot\gamma\right>+2\left<\frac{d}{dt}(m\dot{\gamma}),\dot\gamma\right>\right).
\end{align*}
Replacing $\left<\frac{d}{dt}(m\dot{\gamma}),\dot{\gamma}\right>$ by 
$-f'(\Vert\gamma\Vert^2) \left<\dot\gamma,\gamma\right>\left<\dot\gamma,m\dot\gamma\right>$, we get
$$
\dot{K}(t)=e^{f(\Vert\gamma\Vert^2)}f'(\Vert\gamma\Vert^2)\big(\left<\dot\gamma,\gamma\right>\left<\dot\gamma,m\dot\gamma\right>-\left<\dot\gamma,\gamma\right>\left<m\dot{\gamma},\dot\gamma\right>\big)=0.
$$
Therefore, $t\mapsto K(t)$ is constant, which proves the second statement. We simply denote its constant value as $K$. We can now re-write the second variation of the energy along $\gamma$ as
$$
    \label{eq:secondvarentemp3}\begin{aligned}
d^2E_\gamma(\mu,\mu)&=
\int_0^1g_\gamma(\dot\mu,\dot\mu)+4f'(\Vert\gamma\Vert^2)\left<\gamma,\mu\right>g_\gamma(\dot{\gamma},\dot\mu)dt
\\
&+K\int_0^1f'(\Vert\gamma\Vert^2)\Vert \mu\Vert^2+2(f''(\Vert\gamma\Vert^2)+f'(\Vert\gamma\Vert^2)^{2})\left<\gamma,\mu\right>^2dt.\end{aligned}
$$
which proves the remaining part of the Theorem.
\end{proof}

\subsection{Christoffel symbols and the geodesic equation}
In this Section we aim to study the geodesic equation of the metric $g$. We start by calculating the Christoffel symbols of the metric $g$. Note, that in this infinite dimensional (weak Riemannian) setting the existence of Christoffel symbol
is not guaranteed; a phenomenon, which we will also observe in the context of the present metric:
\begin{theorem}[Christoffel symbol and geodesic equation]\label{th:christoffel}
Let $m\colon\bN\to(0,\infty)$ and  $f\in C^{\infty}(\mathbb R_{\geq 0},\mathbb R)$ be such that $g$, as defined in~\eqref{eq:metric:g}, induces a Riemannian metric on $\mathfrak h^s$, for some $s\in[0,\infty]$. For finite $s$ the Christoffel symbols and the geodesic equation exist on $\mathfrak h^s$ if and only if $\inf_{i\geq 1} m_i >0$ or $f'\equiv 0$. For $s=\infty$, i.e., for the space of rapidly decaying sequences $\mathfrak h^{\infty}$, the Christoffel symbol and the geodesic equation exist if and only if $m$ does not decay faster than polynomial or $f'\equiv 0$. 

In either case, if they exists, the Christoffel symbol is given by
\begin{equation}\label{eq:Christoffel}
\Ga_x(u,v)
=f'(\|x\|^2)\left(
  \langle x,u \rangle v
+\langle x,v \rangle u
- \langle mu, v\rangle m^{-1}x \right)
\end{equation}
and, consequently, the geodesic equation reads as
    \begin{align}\label{eq:geodesic_radial_f_m}
        \ddot{x}= f'(\|x\|^2) \left(  -2 \langle x, \dot x) \dot x +\langle m\dot x, \dot x\rangle m^{-1}x\right).
    \end{align}
\end{theorem}
\begin{proof}
Let $M$ be either $\mathfrak h^s$ or $\mathfrak h^{\infty}$. 
The desired formula for the geodesic equation follows directly from the first variational formula in~Proposition \ref{prop:firstvaren}, and one obtains the formula for the Christoffel symbol by symmetrization.

Investigating the formula for the Christoffel symbol, one observes, that  the  third term is problematic. Indeed, it is straightforward to see that the Christoffel symbol exists if and only if for any point $x \in M$
the element-wise product $m\i x$ belongs to $M$ again.

Thus, if $m$ has polynomial decay the Christoffel symbol does exist if the metric is considered on the space of rapidly decreasing sequences. On the larger space $\mathfrak h^s$, the existence follows if and only if $\inf_{i\geq 1} m_i>0$. To see the \emph{if} part, let us set  $c\coloneqq \inf_{i\geq 1} m_i>0$ then $\sup_i 1/ m_i=1/c\coloneqq C<\infty$. For $x\in \mathfrak h^s$, we have $\|m^{-1}x\|_{\mathfrak h^s}^2\leq \|C x\|_{\mathfrak h^s}^2=C^{2}\|x\|_{\mathfrak h^s}^2<\infty$. To show the \emph{only if} part we  
assume for contradiction that $\inf_{i\geq 1} m_i=0$. Then we can choose a subsequence $i_k$ so that $1/m_{i_k}> k$ for $k=1,2,\ldots$. We then consider the sequence $x$, given by  
\begin{align}
     x_i=\left\{
\begin{array}{ll}
 \frac{1}{i_k^{s}k}& \text{ if $i=i_k$} \\
0 & \, \textrm{otherwise} \\
\end{array}
\right.
 \end{align}
 We first verify $x\in \mathfrak h^s$ as
\begin{align}
    \| x\|_{\mathfrak h^s}^2
    =\sum_{i}i^{2s}x_i^2
    =\sum_{k} i_k^{2s} i_k^{-2s} k^{-2}=\sum_k k^{-2}< \infty.
\end{align}
We then compute
\begin{align}
    \| m^{-1} x\|_{\mathfrak h^s}^2
    =\sum_i i^{2s} \left|\frac{x_i}{m_i}\right|^{2}
    =\sum_k i_k^{2s} \frac{1}{i_k^{2s} k^2 m_{i_k}^2}>\sum_k \frac{k^2}{k^2}=\sum_k 1 =\infty,
\end{align}
which concludes the proof for the Christoffel symbol. The result for the geodesic equation follows immediately. 
\end{proof}

\begin{remark}
    To prove $m^{-1} x\in \mathfrak h^s$ for all $x\in \mathfrak h^s$ if and only if $\inf_{i\geq 1} |m_i|>0$, we can alternatively show that the operator $T_{m^{-1}}\colon x \to m^{-1} x$ is a bounded operator in $\mathfrak h^s$ under the same necessary and sufficient condition, for which the proof is somewhat less technical. The equivalence between them can be shown using the closed graph theorem as $\mathfrak h^s$ is a Banach space. 
\end{remark}


\subsection{Sectional curvature}
In this section, we aim to study boundedness properties of the sectional curvature. Here we will restrict our investigations to the space $\mathfrak h^{\infty}$, as we are mostly interested in the case where $m_i\to 0$ (where the vanishing geodesic distance phenomenon occurs) and this requires us to restrict our investigations to this smaller space. 
\begin{theorem}[Sectional curvature]\label{th:sectional_curvature_formula}
Let $m\colon\bN\to(0,\infty)$ and  $f\in C^{\infty}(\mathbb R_{\geq 0},\mathbb R)$ be such that $g$, as defined in~\eqref{eq:metric:g}, induces a Riemannian metric on $\mathfrak h^{\infty}$. Assume, furthermore that $m$ does not decay faster than polynomial so that the Christoffel symbol is well-defined. 
    
Then the sectional curvature of the plane spanned by $g$-orthonormal $u,v\in T_x\mathfrak h^{\infty}$ is given by 
\begin{equation}\label{eq::sectional_curvature}
\begin{aligned}
    K_x(u,v)
    =&f'(\|x\|^2)^2 \left(\langle x,u\rangle^2+ \langle x,v\rangle^2 - e^{-f(\|x\|^2)}\langle m^{-1} x ,x \rangle\right)\\
    &\quad -f'(\|x\|^2)\left(\langle u,u\rangle + \langle v,v\rangle \right)
     -2f''(\|x\|^2)\left( \langle x,u\rangle^2 + \langle x,v\rangle^2 \right).
    \end{aligned}
\end{equation}
The sectional curvature $K$ is unbounded at $x\in \frak{h}^\infty$ if and only if $f'(\|x\|^2)\neq 0$ and $\inf_{i\geq 1} m_i=0$.
\end{theorem}

\begin{proof}
We first recall the formula for the sectional curvature, which is given by
\begin{align}\label{eq:curvature_formula}
    K_x(u,v)=\frac{g_x(R_x(u,v)v, u)}{g_x(u,u)g_x(v,v)-g_x(u,v)^2}
\end{align}
using the Riemann curvature tensor $R$. In the following computations we will use the assumption that $u$ and $v$ are $g$-orthonormal at $x$, that is $g_x(u,u)=g_x(v,v)=1$ and $g_x(u,v)=0$ namely $\langle mu, v\rangle=0$ since $e^{f}>0$. Consequently, the denominator of the formula \eqref{eq:curvature_formula} is $1$.

To calculate the Riemann curvature tensor we use the well-known formula 
\begin{align}
    R_x(u,v)v
    &= \Gamma_x(u, \Gamma_x(v,v)) + D_u (\Gamma_x(v,v)) - \Gamma_x(v, \Gamma_x(u,v)) - D_v (\Gamma_x(u,v)) 
\end{align}
where $D_u$ and $D_v$ denote the directional derivative in direction $u$ and $v$. Here we used tangent vectors $u,v$ defined at $x$ to construct constant vector fields $u,v$ on $\frak{s}$, with a slight abuse of notations. The constancy of $u$ and $v$ leads to $[u,v]=0$, $D_u v=0$, and $D_v u=0$. 

It remains to compute each of the four terms. 
For the computation, we write $L=\|x\| ^2$ for simplicity.
Using \eqref{eq:Christoffel} we have
\begin{align}
\Ga_x(v,v)
= f'(L) \left(2 \langle x,v \rangle v -  \langle v,mv\rangle m^{-1}x   \right) 
\end{align}
and thus we obtain
\begin{align}
    \Gamma_x(u,\Gamma_x(v,v))
    &=f'(L)^2 \Big( 2\langle x,u \rangle \langle x,v\rangle v + 2\langle x,v\rangle^2 u - \langle m^{-1} x, x\rangle \langle m v,v\rangle u  \Big)
\end{align}
We then get 
\begin{align}
    g_x (\Gamma_x(u, \Gamma_x(v,v)),u)=f'(L)^2 \left(  2\langle x,v\rangle^2 - e^{-f(L)} \langle m^{-1}x,x\rangle\right)
\end{align}
Next we compute 
\begin{align}
    D_u(\Gamma(v,v))
    &= D_u  f'(L) \left( 2\langle x,v\rangle v - \langle mv,v \rangle m^{-1}x \right)
     +  f' (L) \left( 2\langle u,v \rangle v - \langle mv,v\rangle  m^{-1}u \right) 
\end{align}
and get 
\begin{align}
    g_x (D_u\Gamma_x(v,v),u)= - 2 f''(L) \langle x,u \rangle^2 - f'(L)\langle u,u\rangle.
\end{align}
For the third term we use  
\begin{align}
    \Ga_x(u,v)
= f'(L)\left( \langle x,v \rangle u + \langle x,u \rangle v -  \langle mu,v\rangle m^{-1}x   \right) 
\end{align}
to obtain
\begin{align}
    \Gamma(v,\Gamma(u,v))
    =f'(L)^2 \left( 3\langle x,v \rangle \langle x,u \rangle v + \langle x,v\rangle^2 u - \langle mv,v\rangle \langle x,u\rangle m^{-1}x\right).
\end{align}
We then get 
\begin{align}
    - g_x (\Gamma_x(v, \Gamma_x(u,v)),u)
    =f'(L)^2 \left( -\langle x,v\rangle^2 + \langle x,u\rangle^2 \right).
\end{align}
Finally for the last term we compute 
\begin{align}
    D_v(\Gamma(u,v))
    =&D_v f'(L) \left( \langle x,v\rangle u+\langle x,u\rangle v\right) +f'(L)\left(\langle v,v \rangle u+\langle v,u\rangle v  \right)
\end{align}
and get 
\begin{align}
    - g_x (D_v (\Gamma_x(u,v)),u) 
    =     -2f''(L) \langle x,v\rangle^2 
    - f'(L) \langle v,v\rangle
\end{align}
By concatenating the above four expressions we obtain the stated expression \eqref{eq::sectional_curvature}.

It remains to show the statements on boundedness (unboundedness, resp.) of the sectional curvature.  We start by showing the unboundedness:
therefore consider a fixed $x\in \mathfrak h^{\infty}$ with $f'(\|x\|^2)\neq 0$. From here on let $C=e^{f(\|x\|^2)}$.
Using the assumption that $m$ decays at most polynomial we have that $m^{-1}x\in \mathfrak h^{\infty}$ for any $x\in \mathfrak h^{\infty}$ and hence $\langle x,m^{-1}x \rangle$ is finite. 

Now consider a fixed tangent vector $v = (1/\sqrt{m_1 C},0,\ldots)$ and a sequence of tangent vectors $\{u^n\}_n$  defined via $u^n=(0,\ldots, 0,\frac{1}{\sqrt{m_n C}},0,\ldots)$. Note that $g_x(v, v)=g_x(u^n, u^n)=1$ and $g_x(u^n, v)=0$ for $n>1$. 

In the expression \eqref{eq::sectional_curvature}, the terms $\langle x,v\rangle^2=x_1^2 /C m_1 $ and $\langle v,v \rangle=1/C m_1$ are clearly bounded. Furthermore, we have  
\begin{align}
    \langle x, u^n\rangle=\frac{1}{\sqrt{C}} \frac{x_n}{\sqrt{m_n}} \to 0 \text{ as } n\to \infty 
\end{align}
as $m$ decays at fastest polynomial and $x$ decays faster than any polynomial. Finally, 
\begin{align}
    \sup_n\langle u^n, u^n \rangle=\sup_n\frac{1}{m_n C}=\infty,
\end{align}
which proves the unboundedness of the sectional curvature at $x$.

To show the reverse direction, we first consider the case that $f'(\|x\|^2)=0$. In this case,
\[
K_x(u,v)
=
-2f''(\|x\|^2)
\bigl(\langle x,u\rangle^2+\langle x,v\rangle^2\bigr).
\]
Using Cauchy–Schwarz and the $g_x$-normality of $u$ and $v$ we calculate
\begin{align}
|K_x(u,v)|&=2|f''(\|x\|^2)|e^{f(\|x\|^2)}e^{-f(\|x\|^2)}
\bigl|\langle x,m^{-1}mu\rangle^2+\langle x,m^{-1}mv\rangle^2\bigr|
\\&\le
4|f''(\|x\|^2)|e^{-f(\|x\|^2)}
\langle m^{-1}x,x\rangle
<\infty.
\end{align}
Hence the sectional curvature is bounded at $x$.
Next we consider the case  $\inf_{i\geq 1} m_i \coloneqq m_*>0$. Let us fix again $x\in \frak{s}$. By the same argument as above we have that $\langle x, m^{-1}x\rangle$ is finite. Furthermore we note, that $\langle u,u\rangle \leq \frac{1}{m_*}\langle u,u\rangle_m = \frac{1}{m_* C}$ for any $u$ s.t. $g_x(u,u)=1$ (and similarly for $v$). Also, by the Cauchy-Schwartz inequality, we have
\begin{align}
    \langle x,u\rangle^2 \leq  \langle x,x\rangle \langle u,u \rangle\leq \langle x,x\rangle \frac{1}{m_* C},
\end{align}
which concludes the statement.
\end{proof}
As a direct consequence we obtain that any metric with vanishing geodesic distance has unbounded  sectional curvature:
\begin{corollary}\label{cor:vanishingimpliesunboundedcurv}
Let $m\colon\bN\to(0,\infty)$ and  $f\in C^{\infty}(\mathbb R_{\geq 0},\mathbb R)$ be such that $g$, as defined in~\eqref{eq:metric:g}, induces a Riemannian metric with vanishing geodesic distance on $\mathfrak h^{\infty}$. Assume, furthermore that $m$ does not decay faster than polynomial so that the Christoffel symbol is well-defined. 

Then there exists unbounded positive sectional curvature. 
\end{corollary}
\begin{proof}
By Theorem~\ref{thm:riemannian:vanishing} vanishing geodesic distance implies that
$\inf_{i>0}m_i=0$ and that $\inf_{r\in \mathbb R_{\geq 0}} f(r)=-\infty$. The second one implies that there exists $r\in \mathbb R_{\geq 0}$ such that $f'(r)<0$. Thus the unboundedness of the sectional curvature at $x\in\mathfrak h^{\infty}$ follows from Theorem~\ref{th:sectional_curvature_formula} for any $x$ such that $\|x\|^2_{\ell^2}=r$. Note, that the curvature is unbounded from above since $f'(r)<0$.
\end{proof}
\begin{remark}
Note, that the opposite statement of corollary~\ref{cor:vanishingimpliesunboundedcurv} is not true, i.e., there exists Riemannian metrics with (everywhere) unbounded curvature, such that the geodesic distance is non-degenerate. As an example consider the metric $g$ induced by a sequence $m$ with $\inf_{i\in \mathbb N} m_i=0$ and function $f$ s.t. $\lim_{r\to \infty} f(r)\neq -\infty$ and $f'(r)\neq 0$ for all $r\in \mathbb R_{\geq 0}$; e.g.   $f(r)=e^{-r}$ for which $f'(r)=-e^{-r}<0$ for all $r\in \mathbb R_{\geq 0}$ and $\lim_{r\to \infty} f(r)=0\neq -\infty$.  Thus, by Theorem~\ref{th:sectional_curvature_formula}, the sectional curvature of the induced metric $g$ on $\mathfrak h^{\infty}$ is unbounded  for any $x\in \mathfrak h^{\infty}$ but the geodesic distance is non-degenerate by Theorem~\ref{thm:riemannian:vanishing}.
\end{remark}

\section{On existence of minimizing geodesics}
\subsection{Condition for Non-Existence of Locally Minimizing Curves.}
The main theorem in this section will connect the existence of unbounded positive curvature to the non existence of minimizing geodesics:
\begin{theorem}\label{thm:nominimizers}
    \label{th:nomincurve} Let $g$ be a Riemannian metric of the form \eqref{eq:metric:g} on $\mathfrak h^s$. Fix $x,y$ in $\mathfrak h^s$ with $x\neq y$ and consider a curve $\gamma$ in $H^1_{x,y}([0,1],\mathfrak h^s)$. Assume that \begin{enumerate}
        \item $\inf_{i\geq1}m_i=0$,
        \item there exists $t_0\in[0,1]$ such that $f'(\Vert \gamma(t_0)\Vert^2)<0$.
    \end{enumerate}  
    Then there exists a variation $\mu$ in $H^1_{0,0}([0,1],\mathfrak{h}^s)$ with $\mu(0)=\mu(1)=0$ such that for any $\epsilon>0$ small enough, $E(\gamma+\epsilon\mu)<E(\gamma)$. In particular, if $f$ is not nondecreasing on $[\min(\Vert x\Vert^2,\Vert y\Vert^2),\max(\Vert x\Vert^2,\Vert y\Vert^2)],$
    then there are no locally energy minimizing curves between $x$ and $y$.
\end{theorem}
\begin{remark}
Under the hypotheses of Theorem~\ref{th:sectional_curvature_formula}, and assuming that $\inf_i m_i=0$, the condition $f'(\Vert \gamma(t)\Vert^2)<0$ is equivalent to $\gamma$ passing through points with unbounded positive curvature, as one might expect. 
\end{remark}
\begin{remark}
A direct consequence of Theorem~\ref{th:nomincurve} is that, for  metrics on $\mathfrak h^s$ satisfying $\inf_{i\geq1}m_i=0$ and decreasing $f'(r)<0$, there are no locally energy-minimizing curves between any two points $x\neq y$. This can even be generalized the case were $f$ is decreasing, with $f'$ necessarily having discrete zeroes (the first variation formula clearly shows that critical points cannot be included in a given $\ell^2$-sphere). 
\end{remark}
\begin{proof}
    By contradiction, assume that there are no such variations. In particular, $dE_\gamma$ cancels on the dense subspace $\mathcal{C}^\infty([0,1],\mathfrak{h}^\infty)$ and therefore on all of $H^1([0,1],\mathfrak{h}^s)$. This means that $dE_\gamma=0$, and that we can apply Proposition \ref{prop:firstvaren}.

    Now, for $k$ an integer, consider a variation of the form $\mu:t\mapsto h(t)e^k$, with $(e^k)_k$ the canonical $\ell^2$ Hilbert basis. Note that each $e_k$ does belong to $\mathfrak h^\infty$, with $e^k_i=0$ if $i\neq k$ and $e_k^k=1$. In particular, $g_\gamma(e^k,e^k)=m_ke^{f(\Vert\gamma\Vert^2)}$.
    
    We can now also assume:
    \begin{itemize}
        \item[-] H1: There exists $t^*\in[0,1],\ \delta>0$ and $c>0$ such that $I=[t^*-\delta,t^*+\delta]\subset [0,1]$ and for every $t\in I$, $f'(t)<-c$.
        
        \item[-] H2: since $\gamma$ is continuous, there exists a constant $C>0$ such that $$\sup_{t\in I}\left(e^{f(\Vert\gamma\Vert^2)},\vert f'(\Vert\gamma\Vert^2)\vert,\vert f''(\Vert\gamma\Vert^2)\vert\right)\leq C.$$

        \item[-] H3: The real-valued function $h$ is a $\mathcal{C}^\infty$ map, positive on $I$, equal to $0$ on $[0,1]\setminus I$, with 
        $$
        \sup_{t\in[0,1]}(\vert h(t)\vert,\vert h'(t)\vert)\leq C,$$
        increasing $C$ if necessary.
    \end{itemize}

      Then, $\dot\mu=h'(t)u^k$ and Equation \eqref{eq:secondvaren} gives
    \begin{equation}\label{eq:secvarenoned}
    \begin{aligned}
d^2E_\gamma(\mu,\mu)&=
\int_Ih'^2m_ke^{f(\Vert\gamma\Vert^2)}+4f'(\Vert\gamma\Vert^2)\gamma_kh'hm_k\dot\gamma_ke^{f(\Vert\gamma\Vert^2)}dt
\\
&+K\int_If'(\Vert\gamma\Vert^2)h^2+2(f''(\Vert\gamma\Vert^2)+f'(\Vert\gamma\Vert^2)^{2})h^2\gamma_k^2dt.\\
&\leq C^3m_k+4C^4m_k\int_I\gamma_k\dot{\gamma}_kdt-Kc\int_0^1h(t)^2dt+2K(C^3+C^4)\int_0^1\gamma_k^2dt\\
&\leq C^3\left(m_k(1+4C\sup_{[0,1]}\Vert\gamma\Vert^2)+2K(1+C)\Vert \gamma_k\Vert^2_{L^2}\right)-cK\int_0^1h(t)^2dt.
\end{aligned}
    \end{equation}
Here we simply used $H1, H2$ and $H3$ whenever possible, and that $\gamma\dot\gamma=\frac{1}{2}\frac{d}{dt}(\gamma^2)$. Now, since $\gamma$ is in $L^2([0,1],\ell^2)$, we have that $\Vert \gamma_k\Vert^2_{L^2}$ goes to 0 as $k$ goes to infinity, and we can choose $k$ as large as necessary and such that $m_k$ is as small as necessary, we can choose $k$ such that
$$
C^3\left(m_k(1+4\sup_{[0,1]}\Vert\gamma\Vert^2)+2K(1+C)\Vert \gamma_k\Vert^2_{L^2}\right)\leq \frac{1}{2}cK\int_0^1h(t)^2dt.
$$
As a result,
$$
dE^2_\gamma(\mu,\mu)\leq-\frac{1}{2}cK\int_0^1h(t)^2dt<0,
$$
and since $dE_\gamma(\mu)=0$, we have $E(\gamma+\epsilon\mu)<E(\gamma)$ for any $\epsilon>0$ small enough (and $\epsilon<0$ as well).
\end{proof}
\begin{remark}
Note, that in the above proof  we constructed the variation direction in the much smaller space $\mathcal{C}^\infty([0,1],\mathfrak{h}^{\infty})$.
    This means that even if one restricts themselves to smoother curves or curves that belong to higher regularity sequence spaces, i.e., much stronger topologies, no local minimizers can be found either.
\end{remark}

\subsection{Minimizing Curves for Nondecreasing $f$.}
We now consider the special case where $f$ is nondecreasing, so that Theorem \ref{th:nomincurve} never applies. 
Also note that $f$ being non-decreasing means that $f'\geq0$, so that according to Theorem \ref{th:sectional_curvature_formula}, the sectional curvature is bounded from above on each fixed tangent space. 
In the following theorem we show that in some sense, a minimizing curve does exist, but it belongs to a much less regular space.
\begin{theorem}
    \label{th:minfornondecreasingf} Let $g$ be a Riemannian metric of the form \eqref{eq:metric:g} on $\mathfrak h^s$, with $s\in[0,+\infty]$. Assume that $f$ is nondecreasing. 
    
    Then for any $x,y$ in $\mathfrak h^{s'}$, with $s'$ in $[s,+\infty]$, there is a curve $\bar\gamma:[0,1]\rightarrow\mathfrak h^{s'}$ such that:
    \begin{enumerate}
        \item $\bar\gamma$ belongs to $L^\infty([0,1],\mathfrak h^{s'}),$ and more precisely, $\forall t\in[0,1],\ i\in\N,\ \vert\bar\gamma_i(t)\vert\leq\max(\vert x_i\vert,\vert y_i\vert)$.
        \item $\sqrt{m}\bar\gamma$ belongs to $H^1([0,1],\ell^2)$
        \item $E(\bar\gamma)$ is well-defined, and 
        $$ E(\bar\gamma)\leq \inf_{\gamma\in H_{x,y}^1([0,1],\mathfrak{h}^s)} E(\gamma).$$ 
    \end{enumerate}
\end{theorem}
This result echoes the ``no gain no loss" for right-invariant Sobolev metrics on the group of diffeomorphisms \cite{ebin1970groups}, although it is a boundary value problem instead of an initial value one, cf. also the work of Heslin~\cite{heslin2023two} for the Euler equation in dimension two. 

\begin{remark}
    The result indicates that the correct space to look for geodesics is a larger one, which is included in the energy space $L^\infty([0,1],\mathfrak h^s)\cap H^1([0,1],\sqrt{m}^{-1}\ell^2)$. $E$ can clearly be extended continuously to this bigger space when $f$ is nondecreasing. 
\end{remark}
To prove Theorem~\ref{th:minfornondecreasingf} we will need the following Lemma related to the no-loss-no-gain property:
\begin{lemma}\label{lem:subcurve}
    Let $g$ be a Riemannian metric of the form \eqref{eq:metric:g} on $\mathfrak h^s$, with $s\in[0,+\infty]$. Assume that $f$ is nondecreasing. For any two points $x,y$ in $\mathfrak h^s$ and any curve $\gamma$ in $H_{x,y}^1([0,1],\mathfrak h^s)$, there exists another curve $\gamma^*$ in $H^1([0,1],\mathfrak h^s)$ with the same endpoints such that $E(\gamma^*)\leq E(\gamma)$ and
    $$
    \forall i\in \N,\ t\in [0,1], \ \vert\gamma^*_i(t)\vert\leq\max(\vert x_i\vert,\vert y_i\vert).
    $$
    In particular, if $x$ and $y$ belong to $\mathfrak h^{s'}$ for some $s'>s$, then  so does $\gamma^*(t)$  for every $t$ in $[0,1]$.
\end{lemma}
\begin{remark} \label{rem:subgeod}
    Fix a subset $A\subset\mathbb{N}$, and consider $F$ the vector subspace \[\{x\in\mathfrak h^s,\,\forall i\in A,\ x_i=0\}\] equipped with the induced Riemannian metric $g_{\vert F}$. An interesting consequence of Lemma \ref{lem:subcurve} is that $\ell^2$ projection onto $F$ reduces length. This means $\mathrm{dist}^{g_{\vert F}}(x,y)=\mathrm{dist}^g(x,y)$ for every $x,y$ in $F$. In particular, minimizing curves on the Riemannian submanifold $(F,g_{\vert F})$ are actually minimizing curves of the whole space $\mathfrak h^s$.
\end{remark}

\begin{proof} We build $\gamma^*$ simply by stopping it whenever a coordinate goes out of bounds. First, for every integer $i$, define $a_i=\max(\vert x_i\vert,\vert y_i\vert)$. Define $\gamma^*$ by
    $$
    \gamma^*_i(t)=\mathrm{sign}(\gamma_i(t))\min(a_i,\vert\gamma_i(t)\vert).
    $$
    In particular, $\gamma^*(0)=\gamma(0)=x$ and $\gamma^*(1)=\gamma(1)=y$. Moreover,
    $$
    \dot\gamma^*_i(t)=\left\lbrace\begin{aligned}
        &0\ \text{if}\ \vert \gamma_i(t)\vert>a_i\\&
    \dot\gamma_i(t) \ \text{if}\ \vert \gamma_i(t)\vert\leq a_i
    \end{aligned}\right.
    $$
    Then for every $i$, $\gamma_i^*$ belongs to $H^1([0,1],\R)$, and $\vert\gamma_i^*(t)\vert\leq\vert \gamma_i(t)\vert$ for every $t$ in $[0,1]$. In addition, for almost every $t$ in $[0,1]$, $\vert\dot{\gamma}_i^*(t)\vert^2\leq\vert\dot{\gamma}_i(t)\vert^2$. We can deduce
    $$
    \forall\, t\in[0,1],\  \Vert \gamma^*(t)\Vert^2=\sum_i\gamma_i^*(t)^2\leq\sum_i\gamma_i(t)^2=\Vert \gamma(t)\Vert^2,
    $$
    and for a.e. $t$,
    $$
    \left<\dot{\gamma}^*(t),m\dot{\gamma}^*(t)\right>= \sum_im_i\dot\gamma_i^*(t)^2\leq\sum_im_i\dot\gamma_i(t)^2=\left<\dot{\gamma}(t),m\dot{\gamma}(t)\right>.
    $$
    Since $e^f$ is assumed to be nondecreasing, $e^{f(\Vert \gamma^*(t)\Vert^2)}\leq e^{f(\Vert \gamma(t)\Vert^2)}$, so
    $$\begin{aligned}
    E(\gamma^*)&=\frac{1}{2}\int_0^1e^{f(\Vert\gamma^*(t)\Vert^2)}\left<\dot\gamma^*(t),m\dot\gamma^*(t)\right>dt\leq\frac{1}{2}\int_0^1e^{f(\Vert\gamma(t)\Vert^2)}\left<\dot\gamma^*(t),m\dot\gamma^*(t)\right>dt\\
    &\leq \frac{1}{2}\int_0^1e^{f(\Vert\gamma(t)\Vert^2)}\left<\dot\gamma(t),m\dot\gamma(t)\right>dt=E(\gamma).
    \end{aligned}
    $$
This concludes the proof of the lemma.
\end{proof}

\begin{proof}[Proof of Theorem~\ref{th:minfornondecreasingf}]
Fix $x,y\in \mathfrak h^{s'}$, with $s'\geq s$, and denote $a$ the sequence in $\mathfrak h^{s'}$ such that for every integer $i$, $a_i=\max(\vert x_i\vert,\vert y_i\vert)$. Note that $a=(a_i)_i$ satisfies
$$
\Vert a\Vert^2_{\mathfrak h^{s''}}\leq 2\Vert x\Vert^2_{\mathfrak h^{s''}}+2\Vert y\Vert^2_{\mathfrak h^{s''}},\quad s''\in[0,s'].
$$

Now consider a sequence of curves $\gamma^k\in H^1_{x,y}([0,1],\mathfrak h^s)$ such that
$$
E(\gamma^k)\underset{k\rightarrow+\infty}{\longrightarrow}\inf_{\gamma\in H^1_{x,y}([0,1],\mathfrak h^s)} E(\gamma).
$$
We assert that we can assume that for every integers $i, k$ and time $t$ in $[0,1],$ $\vert\gamma^k_i(t)\vert\leq a_i.$ This is a straightforward consequence of Lemma \ref{lem:subcurve}: any curve between $x$ and $y$ can be shortened while satisfying this property.

Now, since $f$ is increasing, we have that for every $k$,
$$\begin{aligned}
\Vert\sqrt{m}\dot{\gamma}^k\Vert^2_{L^2[0,1],\ell^2}&=\int_0^1\left<\sqrt{m}\dot\gamma^k,\sqrt{m}\dot\gamma^k\right>dt=\int_0^1\left<\dot\gamma^k,m\dot\gamma^k\right>dt=\int_0^1e^{f(0)-f(0)}\left<\dot\gamma^k,m\dot\gamma^k\right>dt\\
&\leq \int_0^1e^{f(\Vert\gamma^k(t)\Vert^2)-f(0)}\left<\dot\gamma^k,m\dot\gamma^k\right>dt\\
&=2e^{-f(0)}E(\gamma^k).
\end{aligned}
$$
In particular, the sequence $(\sqrt{m}\dot\gamma^k)_k$ is bounded in the Hilbert space $L^2([0,1],\mathfrak \ell^2)$. This means that (up to extraction of a subsequence) there exists $\alpha\in L^2([0,1],\ell^2)$ such that $(\sqrt{m}\dot\gamma^k)_k$ converges weakly to $\alpha$, that is, for every $p$ in $L^2([0,1],\ell^2)$,
$$
\left<\sqrt{m}\dot\gamma^k,p\right>_{L^2([0,1],\ell^2)}=\int_0^1\left<\sqrt{m}\dot\gamma^k(t),p(t)\right>dt\underset{k\rightarrow\infty}{\longrightarrow} \int_0^1\left<\alpha(t),p(t)\right>dt=\left<\alpha,p\right>_{L^2([0,1],\ell^2)}.
$$
Now for any integer $i$ and time $t$, let $\chi_{[0,t]}:[0,1]\rightarrow\{0,1\}$ be equal to $1$ on $[0,t]$ and $0$ otherwise, and $u^i$ the canonical Hilbert basis of $\ell^2$, i.e. $u_i^i=1$ and $u^i_j=0$ if $i\neq j$. Then
$$\begin{aligned}
\gamma_i^k(t)&=x+\int_0^{t}\dot\gamma^k_i(\theta)d\theta=x+\int_0^{1}\chi_{[0,t]}(\theta)\frac{\sqrt{m}_i}{\sqrt{m_i}}\dot\gamma^k_i(\theta)d\theta\\
&=x+\frac{1}{\sqrt{m_i}}\int_0^{1}\chi_{[0,t]}(\theta)\left<\sqrt{m}\dot\gamma^k(\theta),u_i\right>d\theta\\&=x+\frac{1}{\sqrt{m_i}}\left<\sqrt{m}\dot\gamma^k,\chi_{[0,t]}u^i\right>_{L^2([0,1],\ell^2)}.
\end{aligned}$$

The weak convergence of $(\sqrt{m}\dot{\gamma}^k)_k$ towards $\alpha$ in $L^2([0,1],\ell^2)$ shows that for every time $t$, 
$$
\gamma_i^k(t)\underset{k\rightarrow\infty}{\longrightarrow }x_i+\frac{1}{\sqrt{m_i}}\left<\alpha,\chi_{[0,t]}u^i\right>_{L^2([0,1],\ell^2)}=x_i+\frac{1}{\sqrt{m_i}}\int_0^t\alpha_i(\theta)d\theta.
$$
This lets us define $\bar\gamma$ coordinate by coordinate with the formula
$$
\bar\gamma_i(t)=x_i+\frac{1}{\sqrt{m_i}}\int_0^t\alpha_i(\theta)d\theta,\quad i\in \mathbb{N},\ t\in[0,1]. 
$$
In particular, each $\gamma^k_i$ converges pointwise towards $\bar{\gamma}$, and $t\mapsto\sqrt{m}\bar\gamma(t)$ belongs to $H^1([0,1],\ell^2)$, with derivative $\alpha$. Moreover, for every $i$, the sequence of functions $(\gamma^k_i)$ is equicontinous. Indeed, for every $s<t\in[0,1]$, 
$$\begin{aligned}
\vert \gamma^k_i(t)-\gamma^k_i(s)\vert&=\left\vert\left<\chi_{[s,t]},\dot{\gamma}_i^k \right>_{L^2([0,1],\mathbb R}\right\vert
\leq \sqrt{t-s}\Vert \dot{\gamma}_i^k\Vert_{L^2([0,1],\mathbb R)}\\
&\leq \frac{\sqrt{t-s}}{\sqrt{m_i}}\Vert \sqrt{m}\dot\gamma^k\Vert_{L^2([0,1],\ell^2)}\\
&\leq \frac{\sqrt{t-s}}{\sqrt{m_i}}\sqrt{2e^{-f(0)}}E(\gamma^k)\underset{t-s\rightarrow0}{\longrightarrow} 0.
\end{aligned}
$$
So we have an equicontinuous sequence of functions that converge pointwise to a limit: that convergence is uniform, that is, for every $i$,
\begin{equation}
    \label{eq:unifconv}
\sup_{[0,1]}\vert \bar\gamma_i(t)-\gamma^k_i(t)\vert \underset{k\rightarrow\infty}{\longrightarrow}0.
\end{equation}
We can now deduce that $t\mapsto\Vert\gamma^k(t)\Vert^2$ converges uniformly towards $\mapsto\Vert\bar\gamma(t)\Vert^2$. Indeed, we took $\vert\gamma^k_i\vert\leq a_i$, with $a\in \ell^2$, so we also have $\vert\bar\gamma_i\vert\leq a_i$. But then, for any positive integer $N$,
$$
\sup_{t\in[0,1]}\vert\Vert\bar\gamma(t)\Vert^2-\Vert\gamma^k(t)\Vert^2\vert\leq \sum_{i\leq N}\max_{t\in[0,1]}\vert \bar\gamma_i(t)^2-\gamma_i^k(t)^2\vert +2\sum_{i>N}a_i^2
$$
 Since $a$ is in $\ell^2$, $\sum_{i>N}a_i^2$ goes to 0 as $N$ goes to infinity. Since the first term of the right-hand side goes to $0$ as $k$ goes to infinity for any fixed $N$ due to \eqref{eq:unifconv}, we proved 
 $$
 \lim_{k\rightarrow\infty}\sup_{t\in[0,1]}\vert\Vert\bar\gamma(t)\Vert^2-\Vert\gamma^k(t)\Vert^2\vert=0.
 $$
From there, $e^{f(\Vert\gamma^k\Vert^2)}$ also converges uniformly towards $e^{f(\Vert\bar\gamma\Vert^2)}$. 

To conclude,
$$\begin{aligned}
\int_0^1e^{f(\Vert\gamma^k(t)\Vert^2)}\left<\dot\gamma^k,m\dot\gamma^k\right>dt&=\int_0^1\left(e^{f(\Vert\gamma^k(t)\Vert^2)}-e^{f(\Vert\bar\gamma(t)\Vert^2)}\right)\left<\dot\gamma^k,m\dot\gamma^k\right>dt\\
&+\int_0^1e^{f(\Vert\bar\gamma(t)\Vert^2)}\left<\dot\gamma^k,m\dot\gamma^k\right>dt
\end{aligned}
$$
On the right-hand side, the first term satisfies
$$
\int_0^1\left(e^{f(\Vert\gamma^k(t)\Vert^2)}-e^{f(\Vert\bar\gamma(t)\Vert^2)}\right)\left<\dot\gamma^k,m\dot\gamma^k\right>dt\leq \sup_{t\in[0,1]}\left(e^{f(\Vert\gamma^k(t)\Vert^2)}-e^{f(\Vert\bar\gamma(t)\Vert^2)}\right)\int_0^1\left<\dot\gamma^k,m\dot\gamma^k\right>dt,
$$
which is a product of a sequence with limit zero and a bounded sequence, and therefore has limit equal to 0. 

For the second term, $(e^{f(\Vert\bar\gamma\Vert^2)/2}\sqrt{m}\dot{\gamma}^k)_k$ also converges weakly in $\ell^2$ as a product of a bounded function with a weakly converging sequence. Taking the infimum limit therefore yields
$$\begin{aligned}
\inf_{\gamma\in H_{x,y}^1([0,1],\mathfrak h^s)} E(\gamma)&=\liminf_kE(\gamma^k)=\liminf_k\frac{1}{2}\Vert e^{f(\Vert\bar\gamma\Vert^2)/2}\sqrt{m}\dot{\gamma}^k\Vert_{L^2([0,1]\ell^2)}^2\\&\geq  \frac{1}{2}\int_0^1e^{f(\Vert\bar\gamma(t)\Vert^2)}\left<\dot{\bar\gamma},m\dot{\bar\gamma}\right>dt=E(\bar\gamma).
\end{aligned}
$$
\end{proof}

\section{Completeness properties and the Hopf-Rinow theorem}\label{sec:compl}

In this section we study completeness properties. Namely, we study the metric completeness, the geodesic completeness, as well as the breaking of the Hopf-Rinow theorem.

\subsection{Metric Completeness}
In this subsection, we establish a complete characterization of metric completeness in our setting. 

\begin{definition}[Finite escape]\label{def: no finite escape}
     We say a metric $g$ admits \emph{finite escape} if
      \begin{align}
        \int^\infty_0 e^{f(z^2)/2}dz<\infty.
    \end{align}
     If this integral diverges, we say  $g$ is not of \emph{finite escape}. 
\end{definition}
When $g$ admits finite escape, a straight line from the origin along any axis reaches infinity with finite length, as we will show in the proof of Theorem \ref{th:metric completeness}.

\noindent \textbf{Assumption}. Throughout this subsection, we assume that Riemannian metric $g$ induces a genuine metric $\dist_g$ (i.e., $\dist_g$ is non-degenerate, cf.\ Theorem~\ref{thm:riemannian:vanishing}) on $\mathfrak{h}^s$, where $s\in[0,\infty]$ is as in the respective statement. Indeed, if $\dist_g$ vanishes, such as for the metrics studied in Theorem~\ref{thm:riemannian:vanishing}, then the whole space collapses to one point, which could be interpreted as a (pseudo)metrically complete one-point space. We exclude this situation.

We now state the main result of this subsection.
\begin{theorem}\label{th:metric completeness}
Let $g$ be a Riemannian metric of the form~\eqref{eq:metric:g} on $\mathfrak h^s$ for some $s\in [0,\infty ]$.
Then $(\frak{h}^s, \dist_g)$ is metrically complete if and only if $g$ is a strong metric and is not of finite escape.
 \end{theorem}
 Since the Fr\'echet space $\frak h^\infty$ admits no strong Riemannian metrics, the following is an immediate consequence.
 \begin{corollary}
     Let $g$ be a Riemannian metric of the form~\eqref{eq:metric:g} on $\frak h^\infty$, then $(\frak h^\infty, \dist_g)$ is metrically incomplete.
 \end{corollary}

    
Proving Theorem \ref{th:metric completeness} is relatively easy \emph{if} $g$ is assumed to be a strong metric \emph{and} $e^f$ is bounded from above and below away from zero. Under these assumptions the induced distance would become bi-Lipschitz equivalent to the $\frak h^s$ norm, which immediately  implies that the corresponding space is metrically complete. In the generality of our setting the proof becomes significantly more complicated and we will need to prove a technical lemma first:
\begin{lemma}\label{lem: strong bounded sets}
Let $g$ be a Riemannian metric of the form~\eqref{eq:metric:g} on $\mathfrak{h}^s$ for some $s\in[0,\infty]$. Assume $m_*:=\inf_i m_i>0$. Then any curve $\gamma$ has length bounded from below by
\[
L(\gamma)\ge \sqrt{m_*}\int_{\|\gamma(0)\|}^{\max_{t\in[0,1]}\|\gamma(t)\|}e^{f(z^2)/2}dz .
\]
If moreover $g$ is not of finite escape, then the following holds. Let $B$ be a $\dist_g$-bounded subset with diameter $M$. Then there exists a positive number $C$ such that any curve with endpoints in $B$ and length less than $M+1$ must remain in the $\mathfrak{h}^0$-ball of radius $C$ centered at $0$.
\end{lemma}

\begin{proof}
Consider a curve $\gamma\in H^1([0,1],\mathfrak h^s)$. Then for any $t$ in $[0,1]$,
$$
L(\gamma_{\vert [0,t]})=\int_0^te^{f(\Vert\gamma(s)\Vert ^2)/2}\sqrt{\sum_im_i\dot\gamma_i^2(s)}ds\geq \sqrt{m_*}\int_0^te^{f(\Vert\gamma(s)\Vert^2)/2}\Vert \dot\gamma\Vert ds.
$$
Moreover, $\frac{d}{ds}\Vert \gamma(s)\Vert=\frac{\left<\dot\gamma,\gamma \right>}{\Vert\gamma\Vert}\leq\frac{\Vert\dot\gamma\Vert \Vert\gamma\Vert}{\Vert\gamma\Vert}=\Vert \dot\gamma\Vert,$ so
$$
L(\gamma_{\vert [0,t]})\geq\sqrt{m_*}\int_0^t\underset{\displaystyle \tiny\,=\frac{d}{ds}\int_{\Vert\gamma(0)\Vert}^{\Vert \gamma(s)\Vert}e^{f(z^2)/2}dz}{\underbrace{e^{f(\Vert\gamma(s)\Vert^2)/2}\frac{d}{ds}\Vert \gamma(s)\Vert}} ds=\sqrt{m_*}\int_{\Vert\gamma(0)\Vert}^{\Vert\gamma(t)\Vert}e^{f(z)^2/2}dz.
$$
In particular,
$$
L(\gamma)=\max_{t\in[0,1]}L(\gamma_{\vert [0,t]})\geq\sqrt{m_*}\int_{\Vert\gamma(0)\Vert}^{\max_t\Vert\gamma(t)\Vert}e^{f(z^2)/2}dz.
$$
This proves the first part of the lemma.

Now assume in addition that $g$ is not of finite escape. Let $B\subset\mathfrak{h}^s$ with finite $\dist_g$-diameter $M>0$, and assume that the curve $\gamma$ has endpoints $x,y\in B$ and $L(\gamma)\le M+1$.
Denoting $F_a:b\in [a,+\infty)\mapsto\int_a^be^{f(z^2)/2}dz$, $F_a$ is a continuous function for every $a\geq0$, is increasing, and goes to $+\infty$ at $+\infty$ thanks to the no finite escape hypothesis. Hence, it has a continuous increasing inverse which we denote $G_a:[0,+\infty)\rightarrow[a,+\infty)$. We now get $L(\gamma)\geq \sqrt{m_*}F_{\Vert\gamma(0)\Vert}(\max_t\Vert \gamma(t)\Vert)$, so that
$$
\max_{t\in[0,1]}\Vert \gamma(t)\Vert\leq G_{\Vert \gamma(0)\Vert}\left(\frac{L(\gamma)}{\sqrt{m_*}}\right)\leq G_{\Vert\gamma(0)\Vert}\left(\frac{M+1}{\sqrt{m_*}}\right)=:C_{\Vert\gamma(0)\Vert}
$$
 The first consequence is that for any two points $x$ and $y$ in $B,$  we have $\Vert y\Vert \leq C_{\Vert x\Vert}$, so $B$ itself is $\mathfrak h^0$-bounded by $C_{\Vert x\Vert}$. But by construction, $a\mapsto C_a=G_a\left(\frac{M+1}{\sqrt{m_*}}\right)$ is increasing. This means that
$$
\max_{t\in[0,1]}\Vert \gamma(t)\Vert\leq \max_{0\leq a\leq C_{\Vert x\Vert}} C_a=C_{C_{\Vert x\Vert}}:=C<+\infty.
$$
Consequently, any curve $\gamma$ with endpoints in $B$ and length less than $M+1$ must remain within the $\mathfrak h^0-$ball of center $0$ and radius $C$.
\end{proof}

This allows us to prove that for strong metrics of no finite escape, Cauchy sequences are also Cauchy in $\mathfrak h^s$, which in turn provides the sufficient condition of  Theorem \ref{th:metric completeness}:
\begin{proof}[Proof of sufficient condition of Theorem \ref{th:metric completeness}]
We consider a strong Riemannian metric of no escape on $\mathfrak h^s$. Note that for a strong metric, we have $\inf_i\frac{m_i}{i^{2s}}>0$, so the condition $\inf_i m_i>0$ is satisfied.

Consider a $\dist_g$-Cauchy sequence $(x_n)_{n\in \mathbb N}$ in $\mathfrak h^s$. Then, this sequence is $\dist_g$-bounded, which, using Lemma \ref{lem: strong bounded sets}, means that there is a $C>0$ such that any curve $\gamma$ between some $x_k$ and $x_l$ with length less than $\sup_{k,l}\dist_g(x_k,x_l)+1$ must satisfy $\max_t\Vert\gamma(t)\Vert\leq C$. 

Denoting $c=\min_{z\in[0,C]}e^{f(z^2)/2}$, we have, for any $k,l,$ and any curve $\gamma$ between $x_k$ and $x_l$ that lies within the $\mathfrak h^0-$ball of radius $C$,
\begin{align*}
\int_0^1\Vert \dot\gamma (t)\Vert_{\mathfrak h^s}dt&\leq\frac{1}{c}\int_0^1e^{f(\Vert \gamma(t)\Vert^2)/2}\Vert \dot\gamma (t)\Vert_{\mathfrak h^s}dt\\
&\leq \sup_i\frac{i^s}{\sqrt{m_i}c}\int_0^1e^{f(\Vert \gamma (t)\Vert^2)/2}\sqrt{ \left<\dot\gamma(t),m\dot\gamma(t)\right>}dt\\
&=\sup_i\frac{i^s}{\sqrt{m_i}c} L(\gamma)
\end{align*}
Taking the infimum over all such curves, we get
$
\Vert x_k-x_l\Vert_{\mathfrak h^s}\leq \sup_i\frac{i^s}{\sqrt{m_i}c}\dist_g(x_k,x_l).
$
Hence, $(x_n)_n$ is Cauchy for $\mathfrak h^s$, which is Hilbert. Therefore, $(x_n)_n$ converges in $\mathfrak h^s$ towards some limit $x_*$. However, for strong Riemannian metrics on Hilbert manifolds, the topology induced by the Riemannian distance coincides with the intrinsic manifold topology. In particular, $\mathfrak h^s$-converging sequences also converge with respect to $\dist_g$. The distance $\dist_g$ is indeed complete.
\end{proof}

 In the remainder of the subsection, we prove the necessary condition in Theorem \ref{th:metric completeness}. 
 We first observe that a mildly strong yet weak metric induces the following inclusions of spaces:
 \begin{lemma}\label{lem:hs lm inclusions}
Let $g$ be a Riemannian metric of the form~\eqref{eq:metric:g} on $\mathfrak h^s$ with $s\in(0,\infty]$ such that $\inf_i m_i>0$. Suppose $g$ is a genuinely weak metric (i.e., $\inf_i\frac{m_i}{i^{2s}}=0$ if $s<\infty$). Then,
\begin{align}
    \frak h^s\subsetneq \ell(m)\subset \ell^2,
\end{align}
where $\ell(m)=\{x \mid \|x\|_m<\infty\}$ with $\|x \|_m^2\coloneqq \sum_i m_i x_i^2$.
 \end{lemma}
 \begin{proof}
 We first prove the statement for $s<\infty$. 
To begin with, we show $\ell(m)\subset \ell^2$.  Suppose $x\in \ell(m)$. Since $m_*=\inf_i m_i>0$ by assumption, we have
\begin{align}
    \|x\|^2\leq \sum_i \frac{m_i}{m_*} x_i^2= \frac{1}{m_*}\|x \|_m^2<\infty,
\end{align}
which shows $x\in\ell^2$.

We then prove $\frak h^s\subsetneq \ell(m)$. We first show the inclusion $\frak h^s\subset \ell(m)$. 

Since $g$ is a metric on $\frak h^s$, we have $C_m\coloneqq\sup_i \frac{m_i}{i^{2s}}<\infty$, namely $m_i\leq C_m i^{2s}$ for all $i$.
Then, for any $x\in \frak h^s$ we have 
\begin{align}
    \|x\|_m^2=\sum_i m_i x_i^2\leq C_m \sum_i i^{2s} x_i^2<\infty.
\end{align}

We then show $\frak h^s\neq \ell(m)$.
Since $g$ is a genuinely weak metric i.e., $\inf_i \frac{m_i}{i^{2s}}=0$, we can take a subsequence $\{i_k\}_k$  so that $\frac{m_{i_k}}{i_k^{2s}}<2^{-k}$ for every $k$. Using this, let us define $x$ by 
\begin{align}
     x_i=\left\{
\begin{array}{ll}
 \frac{1}{i_k^{s}}& \text{ if $i=i_k$} \\
0 & \, \textrm{otherwise} \\
\end{array}
\right.
 \end{align}
Then we compute
\begin{align}
    \|x\|_{\frak h^s}^2=\sum_i i^{2s}x_i^2=\sum_k i_k^{2s}\frac{1}{i_k^{2s}}=\sum_k 1=\infty \quad \Rightarrow \quad x\notin \frak h^s,
\end{align}
and
\begin{align}
    \|x\|_{m}^2=\sum_i m_i x_i^2= \sum_k\frac{m_{i_k}}{i_k^{2s}}\leq \sum_k 2^{-k}=1 \quad \Rightarrow \quad x\in \ell(m),
\end{align}
which shows $\frak h^s\neq \ell(m)$.

It remains to consider $s=\infty$. Since $g$ is a weak metric on $\mathfrak{h}^\infty$, $m$ grows at most polynomially i.e., $m_i\le C_mi^{N}$ for some positive integer $N$. Hence $g$ is also a weak metric on $\mathfrak{h}^{s'}$ with $s':=N/2$. The argument for $s<\infty$ gives $\mathfrak{h}^{s'}\subset\ell(m)$. Note that this step only uses $\sup_i m_i/i^{2s'}<\infty$, and not that $g$ is genuinely weak on $\mathfrak{h}^{s'}$. Since $\mathfrak{h}^\infty\subsetneq\mathfrak{h}^{s'}$, we obtain $\mathfrak{h}^\infty\subsetneq\ell(m)$. The inclusion $\ell(m)\subset\ell^2$ does not depend on $s$.
 \end{proof}

We are now ready to complete the proof of Theorem \ref{th:metric completeness}.
 \begin{proof}[Proof of the necessary condition of Theorem \ref{th:metric completeness}]
 
   We show that $(\frak{h}^s, \dist_g)$ is metrically incomplete if either of the conditions (1). $g$ is a strong metric, (2). $g$ is not of finite escape,  is unsatisfied.
 
  \noindent\textbf{Condition (1) is unsatisfied}:  Here we assume that $g$ is a genuinely weak (not strong) metric. We separately deal with the case of $\inf_i m_i=0$ and of $\inf_i m_i>0$. 
    
    We start by considering the case $\inf_i m_i=0$. 
    This allows us to assume $\inf_{y}e^f>0$, as otherwise $\dist_g$ is degenerate (cf. Theorem \ref{thm:riemannian:vanishing}), violating the standing assumption of the subsection.
We next construct a point sequence which is $\dist_g$ Cauchy yet divergent. Consider $\{x^n\}_n$ by $x^n=\sum_{k=1}^n e_{i_k}$ where  $i_k$ is a subsequence of $i$ which we construct below, and $e_{i_k}$ is a basis element of $\frak h^s$ whose $i_k$ -th element is $1$ and otherwise $0$. Then consider the line segment $\gamma^k:[0,1]\to \frak h^s$ between $x^{k-1}$ and $x^{k}$ given by $\gamma^k=x^{k-1}+te_{i_k}$. Since $\gamma^k(t)$ has $k-1$ entries with $1$ and an entry with $t$ while other entries are zero, namely   $\|\gamma^k(t)\|^2=k-1+t^2$, we have 
    \begin{align}
        L_g(\gamma^k)=\int^1_0 \sqrt{e^{f(\|\gamma^k(t)\|^2)} m_{i_k}}dt=\sqrt{m_{i_k}}\int^1_0 e^{f(k-1 + t^2)/2}dt.
    \end{align} 
    Note that $A_k\coloneqq \int^1_0 e^{f(k-1 + t^2)/2}dt$ is finite due to the continuity of $f$. Since $\inf_i m_i=0$, we can choose $i_k$ so that $\sqrt{m_{i_k}}A_k<2^{-k}$. 
    
    Then for $l>k$, we have
    \begin{align}
        \dist_g(x^k,x^l)
        \leq L_g(\gamma^{k+1})+L_g(\gamma^k)+\ldots +L_g(\gamma^l)
        \leq \sum_{j=k+1}^l 2^{-j}\leq 2^{-k} \to 0 \text{ as } k\to \infty, 
    \end{align}
    which shows $\{x^n\}_n$ is a $\dist_g$ Cauchy sequence. 
    
    Now suppose for contradiction that $x^n$ converges to some $x\in \frak h^s$ with respect to $\dist_g$. Due to the assumption that $c_f\coloneqq \inf_{z\geq 0}e^{f(z^2)}>0$, we have for any path $\gamma$ and any $j$-th coordinate that,
    \begin{align} L_g(\gamma) &= \int e^{f(\|\gamma(t)\|^2)/2} \sqrt{\sum_i m_i\dot\gamma_i(t)^2}dt
    \ge \sqrt{c_f}\sqrt{m_j}\int \,|\dot\gamma_j(t)|\,dt\\ &\ge \sqrt{c_f\,m_j}\, |\gamma_j(1)-\gamma_j(0)|,
    \end{align}
    using the fundamental theorem of calculus. 
    Therefore, we have
    \begin{align}
        \sqrt{c_f\,m_j} |x^n_j - x_j|\leq  \dist_g(x^n,x) \to 0,
    \end{align}
    implying the coordinate-wise convergence $x_j^n\to x_j$ for every $j$.

Note that $x^n$ has $n$ entries with $1$ by construction. This forces the limit $x$ to have infinitely many entries with $1$, leading to $\|x\|=\infty$. This contradicts with $x\in \frak h^s$.

It remains to consider the case $\inf_i m_i>0$.  
Here we assume that $s>0$, as otherwise it would define a strong metric on $\frak h^0=\ell^2$.
Thanks to Lemma \ref{lem:hs lm inclusions}, we may take an element $x\in \ell(m)\setminus \frak h^s$, and define a sequence $\{x^n\}_n$ by truncation $x^n=(x_1,x_2,\ldots, x_n,0,\ldots)$. We show that $\{x^n\}_n$ is $\dist_g$ Cauchy, but does not converge to any element of $\frak h^s$ with respect to $\dist_g$.

First note that, by construction $\{x^n\}_n$ converges to $x$ both in $\ell^2$ norm and $\ell(m)$ norm. Hence $\{x^n\}_n$  is Cauchy both in  $\ell^2$ and $\ell(m)$. 
Note also that $\{x^n\}_n$ is contained in the ball  $B(0,\|x\|)$.

For each pair $x^k$ and $x^l$, their distance is controlled as follows. Consider a straight line segment $\bar \gamma(t)=t x^k+(1-t)x^l$. Then, 
\begin{align}
    \dist_g(x^k,x^l)\leq L_g(\bar \gamma)
    &=\int^1_0 \sqrt{e^{f(\|\gamma(t)\|^2)}\sum_i m_i(x^l_i-x^k_i)^2} dt\\
    &\leq  \sup_{z\in [0, \|x\|]}e^{f(z^2)/2} \| x^l-x^k\|_m,
\end{align}
which goes to zero as $\sup_{z\in [0, |x|]}e^{f(z^2)/2}<\infty$ and $\{x^n\}_n$ is Cauchy in $\ell(m)$. We thus showed  $\{x^n\}_n$ is Cauchy in $\dist_g$. 

We now show that it does not converge in $\frak h^s$ with respect to $\dist_g$. For this, it suffices to show $\liminf_n \dist_g(x^n,y)>0$ for any $y\in \frak h^s$.

First, choose some $R> \|x\|$.
Then it follows from Lemma \ref{lem: strong bounded sets} that, any path $\gamma$ joining $x^n$ and $y$ which is not contained in the ball $B(0,R)$ has length bounded from below:
\begin{align}
    L_g(\gamma)\geq \sqrt{m_*}  \int_{\Vert x^n\Vert}^Re^{f(z^2)/2}dz\geq \sqrt{m_*}  \int_{\Vert x\Vert}^Re^{f(z^2)/2}dz>0,
\end{align}
which is independent of $n$.
The second inequality follows from the fact that $\|x \|\geq \|x^n \|$.

On the other hand for paths contained in $B(0,R)$, we have an estimate
\begin{align} L_g(\gamma) &=\int^1_0 \sqrt{e^{f(\|\gamma(t)\|^2)} \sum_i m_i\partial_t\gamma_i(t)^2}dt\\ &\geq \sqrt{m_*}\sqrt{c_f}\int^1_0  \|\partial_t\gamma(t)\|\,dt
\geq  \sqrt{m_*}\sqrt{c_f} \|y-x^n \|,
\end{align}
where $c_f\coloneqq \min_{z\in[0,R]}e^{f(z^2)}$.
Recall that $x^n$ converges to $x\in \ell^2\setminus \frak h^s$ with respect to $\ell^2$ norm.

Since $y\in\mathfrak{h}^s$ and $x\in\ell^2\setminus\mathfrak{h}^s$, we have $\|y-x\|>0$. So we have by the reverse triangle inequality that,
\begin{align*}
\|y-x^n\|\ge\|y-x\|-\|x-x^n\|\ge\frac{\|y-x\|}{2}
\end{align*}
for $n$ large enough. Hence $L_g(\gamma)\ge\frac12\sqrt{m_*c_f}\,\|y-x\|$ for such $n$.

Therefore, for large enough $n$, any path $\gamma$ connecting $x^n,y$ has length
\begin{align}
    L_g(\gamma)\ge\min\Big\{\sqrt{m_*}\int_{\|x\|}^Re^{f(z^2)/2}dz,\ \tfrac12\sqrt{m_*c_f}\,\|y-x\|\Big\}>0.
\end{align}
Since this lower bound is uniform in $n$, we have $\liminf_n\dist_g(x^n,y)>0$, showing that  the $\dist_g$-Cauchy sequence $(x^n)_n$ does not converge to any $y\in\mathfrak{h}^s$. This concludes the proof for the metric incompleteness.

\noindent\textbf{Condition (2) is unsatisfied}, i.e.,  $g$ allows finite escape, that is, $\int^\infty_0 e^{f(r^2)/2}dr<\infty$, which implies $\inf_{r\geq 0}e^{f(r)}=0$. Since the case of genuinely weak $g$  is covered above, we also assume that $g$ is strong here.

In this case, the sequence $\{x^n\}_n$ defined by $x^n=(n,0,\ldots)$ is not convergent in $(\frak h^s,\dist_g)$. To show the metric incompleteness, we show that it is a Cauchy sequence in $(\frak h^s,\dist_g)$. Define a path $\{\gamma_t\}_t$ by $\gamma_t=(t,0,\ldots)$. Then for integers $k<l$, we have
    \begin{align}
        \dist_g(x^k,x^l)\le L(\gamma_t|_{[k,l]})=\sqrt{m_1}\int_k^l e^{f(t^2)/2}dt<\sqrt{m_1}\int_k^\infty e^{f(t^2)/2}dt .
    \end{align}
    
    The last integral converges to $0$ as $k\to \infty$ due to the assumption $\int^\infty_0 e^{f(z^2)/2}dz<\infty$, showing that $\{x^n\}_n$ is Cauchy. However, if it converged, because a strong Riemannian metric induces the same topology as the manifold topology, it would also converge in $\mathfrak h^s$, which it does not. Hence, $\dist_g$ is therefore not complete.
\end{proof}

\subsection{Geodesic Completeness}
We first give conditions for geodesic completeness and incompleteness:
\begin{theorem}\label{th:geodesic_completeness}
Let $g$ be a metric of the form ~\eqref{eq:metric:g} on $\mathfrak h^s$ with $s\in[0,\infty)$. Suppose in addition that the Christoffel symbol is defined everywhere on $\mathfrak h^s$ (Theorem \ref{th:christoffel}).
Then we have the following results concerning long-time existence (blowup, resp.):

\begin{enumerate} 
\item  If either of the following is satisfied, the space $\frak{h}^s$ is geodesically complete: 
\begin{itemize}
    \item [(a).] $g$ is not of finite escape i.e., $\int_0^\infty e^{f(z^2)/2} dz = \infty$, and $\inf_i m_i>0$.
    \item [(b).] $f'\equiv 0$.
\end{itemize}
\item  If $g$ allows finite escape i.e., $\int_0^\infty e^{f(z^2)/2} dz < \infty$, then there exist initial data on $\frak{h}^s$, which causes a finite-time blow up of the corresponding solution to the geodesic equation.
\end{enumerate}
\end{theorem}

Theorem \ref{th:geodesic_completeness} gives sufficient and necessary condition for geodesic completeness in Hilbert manifolds $\frak h^s$ with $s<\infty$. Note also that for $s<\infty$, the required condition $\inf_i m_i>0$ or $f'\equiv 0$ is already a part of the assumption that the Christoffel symbol is defined everywhere (Theorem \ref{th:christoffel}). Hence, the only additional condition for obtaining geodesic completeness for $s<\infty$ is that $g$ is not of finite-escape.


\begin{openquestion}
    One can extend Theorem \ref{th:geodesic_completeness} to the Fr\'echet  space $\frak h^\infty$ using the fact that $\mathfrak{h}^\infty$ is the projective limit of Hilbert spaces i.e., $\mathfrak{h}^\infty=\bigcap_{s\ge 0}\mathfrak{h}^s$. However, this still does not provide a full characterization of global existence/finite-time blowup of geodesics. This is because the Christoffel symbol globally exists on $\frak h^\infty$; even if $\inf_i m_i=0$ provided that it does not decay faster than all polynomials. Hence there is a gap between the above positive and negative results on this space. 

    On $\frak h^\infty$, the local existence of a geodesic is already highly non-trivial, even if the geodesic vector field is smooth on $\frak h^\infty \times \frak h^\infty$. We will illustrate such a situation in Proposition \ref{prop:non local existence on h infty}.

    Investigating more precise characterizations for local and global existence as well as  their relations to the (un)bounded curvature $\inf_i m_i=0$ and $f'\not\equiv 0$ (Theorem \ref{th:sectional_curvature_formula}) and the vanishing distance condition $\inf_i m_i=0$ and $\inf_{r\geq 0} f(r)=-\infty$ (Theorem \ref{thm:riemannian:vanishing}) would significantly advance the understanding of geometry of the Riemannian manifold $(\frak h^\infty,g)$.
\end{openquestion}


Combining the metric completeness result (Theorem \ref{th:metric completeness}) and the geodesic completeness result (Theorem \ref{th:geodesic_completeness}), we obtain the following corollary:
\begin{corollary}
Let $g$ be a Riemannian metric of the form ~\eqref{eq:metric:g} on $\mathfrak h^s$ for $s\in [0,\infty)$.  Suppose that the corresponding Christoffel symbol is defined everywhere.

If the space $(\frak h^s,\dist_g)$ is metrically complete, then $(\frak h^s,g)$ is geodesically complete. In the special case $s=0$, i.e., for $\frak h^0=\ell^2$, the space is metrically complete if and only if it is geodesically complete and $\inf_i m_i>0$. 
\end{corollary}

\begin{proof}[Proof of Theorem \ref{th:geodesic_completeness}]
    First note that the geodesic equation \eqref{eq:geodesic_radial_f_m} is locally Lipschitz in $T\frak{h}^s=\frak h^s \times \frak h^s$ by our assumed regularity of $f$ and $\inf_i m_i>0$ (or $f'\equiv 0$), which follows from direct computation. Hence the solution exists locally.

When the condition (b) $f'\equiv 0$ is satisfied, the space is flat, and the geodesic completeness holds trivially. 

We now assume the condition (a): $g$ is of no finite escape and $\inf_i m_i>0$. 
We use a bootstrap argument. We establish the persistence of the relaxed regularity, that is, $x(t),\dot x(t)\in \ell^2$ for any $t>0$ and then use it to show $x(t),\dot x(t)\in \frak h^s $. First note that the kinetic energy $E\coloneqq g_{x(t)}(\dot x(t),\dot x(t))=e^{f(\|x\|^2)}\langle m\dot x,\dot x\rangle$ is conserved since $x(t)$ is a geodesic. Hence $\langle \dot x, \dot x\rangle \leq  e^{-f(\|x\|^2)}E/m_*$ where $m_*= \inf_i m_i>0$. 

Since $\partial_t \|x(t)\|=\langle x,\dot x\rangle /\|x\|\leq \| \dot x\|$ by the Cauchy--Schwarz inequality, we have
    \begin{align}\label{eq:dot R inequality}
       \partial_t \|x(t)\| \leq \| \dot x\|\leq \sqrt{\frac{E}{m_*}} e^{-f(\|x\|^2)/2}\eqqcolon C e^{-f(\|x\|^2)/2},
    \end{align} 
    and hence $\partial_t\|x\| e^{f(\|x\|^2)/2}\leq C$. Using the function $F_0(b)\coloneqq\int^b_0 e^{f(z^2)/2}dz$, we obtain
    \begin{align}
        F_0(\|x(t)\|)-F_0(\|x(0)\|)=\int^t_0 \partial_{\tilde t}\bigl(F_0(\|x(\tilde t)\|)\bigr)\,d\tilde t=\int^t_0 e^{f(\|x(\tilde t)\|^2)/2} \partial_{\tilde t} \|x(\tilde t)\| \,d\tilde t\leq Ct.
    \end{align}
    By the no finite escape assumption, $F_0:[0,\infty]\to[0,\infty]$ is bijective, so
    \begin{align}
        \|x(t)\|\leq (F_0)^{-1}(F_0(\|x(0)\|)+Ct)<\infty.
    \end{align} 
    It follows from \eqref{eq:dot R inequality} that $\|\dot x(t)\|\leq C e^{-f(\|x(t)\|^2)/2}<\infty$.
    This shows $(x(t),\dot x(t))\in \ell^2\times \ell^2$.
    
    Using this result, we now show that $x(0),\dot x(0)\in \frak{h}^s$ implies $x(t),\dot x(t)\in \frak{h}^s$. Let us define
    \begin{align}
        H_t\coloneqq A_t + B_t \coloneqq \langle x(t),x(t)\rangle_{\frak{h}^s}+ \langle \dot x(t),\dot x(t)\rangle_{\frak{h}^s}.
    \end{align}
    We show the finiteness of $H_t$ for any $t$. Let us first compute
    \begin{align}
        \frac{d}{dt} A_t 
         = 2 \langle x,\dot x\rangle_{\frak{h}^s}
        \leq 2\| x\|_{\frak{h}^s} \| \dot x\|_{\frak{h}^s} 
        \leq \| x\|_{\frak{h}^s}^2 + \| \dot x\|_{\frak{h}^s}^2=A_t + B_t=H_t 
    \end{align}
    using the Cauchy--Schwarz inequality and Young's inequality.

    Next compute 
    \begin{align}
        \frac{d}{dt}B_t 
        = 2 \langle \dot x,\ddot x\rangle_{\frak{h}^s} 
        = 2 f'(\|x\|^2)\left(\langle m\dot x, \dot x\rangle \langle \dot x, m^{-1}x\rangle_{\frak{h}^s}-2 \langle x,\dot x\rangle \langle \dot x, \dot x\rangle_{\frak{h}^s}\right)
    \end{align}
    using $\ddot x=f'(\|x\|^2)(\langle m\dot x, \dot x\rangle m^{-1}x - 2\langle x,\dot x\rangle \dot x)$.
    Using the conservation of $E=\langle m\dot x,\dot x\rangle e^{f(\|x\|^2)}$, the boundedness  $m_i\geq m_*$, and the Cauchy--Schwarz and Young inequalities, the first term is controlled as
\begin{align}
    |2 f'(\|x\|^2)\langle m\dot x, \dot x\rangle \langle \dot x, m^{-1}x\rangle_{\frak{h}^s}|
    &\leq 2 |f'(\|x\|^2)| E e^{-f(\|x\|^2)} \|\dot x\|_{\frak{h}^s}\|m^{-1}x\|_{\frak{h}^s}\\
    &\leq \frac{2}{m_*} |f'(\|x\|^2)| E e^{-f(\|x\|^2)} \|\dot x\|_{\frak{h}^s}\|x\|_{\frak{h}^s}\\
    & \leq \frac{1}{m_*} |f'(\|x\|^2)| E e^{-f(\|x\|^2)} \left(\|\dot x\|_{\frak{h}^s}^2 + \|x\|_{\frak{h}^s}^2\right)\\
    & = \frac{1}{m_*} |f'(\|x\|^2)| E e^{-f(\|x\|^2)} H_t.
\end{align}
    
The second term is simplified:
    \begin{align}
        - 4 f'(\|x\|^2)\langle x,\dot x\rangle \langle \dot x, \dot x\rangle_{\frak{h}^s}
        = -2 f'(\|x\|^2)\,\partial_t (\|x\|^2)\, B_t.
    \end{align}
Hence we have 
\begin{align}
    \frac{d}{dt}H_t \leq \left(1+|f'(\|x(t)\|^2)|\left(2|\partial_t (\|x\|^2)|+ \frac{E e^{-f(\|x(t)\|^2)}}{m_*}  \right)\right) H_t.
\end{align}
The finiteness of $H_t$ follows from Gr\"onwall's inequality and the finiteness of $\sup_{\tilde t\in [0,t]}\|x(\tilde t)\|$ shown earlier. 

Since the right-hand side of the geodesic equation \eqref{eq:geodesic_radial_f_m} is bounded and Lipschitz on bounded subsets of $\frak h^s\times \frak h^s$, a solution that remains bounded there on an  interval $[0,T^*)$ with some finite $T^*$ extends beyond $T^*$. The same argument applies in backward time, i.e., $(-T^*, 0]$.
This shows the global existence of geodesics on $\frak h^s$ for $s\in[0,\infty)$.




We then show the statement (2). Consider an initial condition $x(0)=0,\dot x(0)=(1,0,\ldots)$. Then the geodesic equation \eqref{eq:geodesic_radial_f_m} reduces to a second order ODE in 1D,
\begin{align}
    \ddot x_1(t)= - f'(x_1(t)^2) x_1(t) \dot x_1(t)^2
\end{align}
with no dependence of $m$. Due to the conservation of the kinetic energy $E\coloneqq g_{x(t)}(\dot x(t),\dot x(t))=e^{f(x_1(t)^2)} m_1\dot x_1(t)^2$, we have $\dot x_1(t)^2=\frac{E}{m_1} e^{-f(x_1(t)^2)}$. Since $\dot x_1(0)=1>0$, we have $\dot x_1(t)>0$ for $t>0$ due to the preservation of $E=e^{f(x_1(t)^2)}m_1 \dot x_1(t)^2>0$. Hence we have an explicit expression of the velocity $\dot x_1(t)=\sqrt{\frac{E}{m_1}}\, e^{-f(x_1(t)^2)/2}\eqqcolon C e^{-f(x_1(t)^2)/2}$. Integrating $\dot x_1(t)e^{f(x_1(t)^2)/2}=C$ in time gives
\begin{align}
    \int^{x_1(t)}_0 e^{f(z^2)/2} dz=Ct.
\end{align}
This implies that $x_1$ blows up to infinity at $t=\frac{1}{C} \int^{\infty}_0 e^{f(z^2)/2} dz<\infty$ by assumption.
\end{proof}

Theorem \ref{th:geodesic_completeness} does not have much infinite-dimensional flavor.  Indeed, in the completeness statement we assume $\inf_i m_i>0$, under which the metric is at least as strong as the $\ell^2$-metric. In addition, the finite-time blow-up in the second statement is realized on a one-dimensional totally geodesic subspace, where a single coordinate $x_1(t)$ escapes to infinity in finite time.

The next proposition,  failure of the local existence on $\mathfrak h^\infty$,  showcases a genuinely infinite-dimensional phenomenon. Every individual coordinate $x_i(t)$ remains finite, while nevertheless $\|x(t)\|$ becomes infinite.

\begin{proposition}\label{prop:non local existence on h infty}
    Let $g$ be a metric of form \eqref{eq:metric:g} on $\frak h^\infty$. Suppose that $m$ decays  polynomially (i.e., $c_m i^{-N}\leq m_i\leq C_m i^{-r}$ with some $c_m, C_m>0$ and $N\ge r>0$), and that $f'(R)>0$ for some $R\geq  0$. Then there exists initial data $x(0),\dot x(0)\in \frak h^\infty\times \frak h^\infty$ for which the geodesic equation admits no  solution in $C^2([0,T]; \frak h^\infty)$ for any $T>0$.
\end{proposition}
Proposition \ref{prop:non local existence on h infty} excludes the case where
$m_i$ decays slower than all polynomials, e.g., $m_i=1/\log(i+1)$.
In fact, we speculate that local existence holds for $m$ with extremely slow decay.

\begin{proof}
Take some \(R>0\) such that \(f'(R)>0\), which exists by assumption.  
Let us then take some small $\varepsilon>0$ such that $\varepsilon^2 \sum_{i=2}^{\infty}e^{-2i^{r/4}}<R$ and define the initial data \((\bar x,\bar v)\in \frak h^\infty\times \frak h^\infty\) by
\begin{align}
     \bar x_i&=\left\{
\begin{array}{ll}
\left(
R-\varepsilon^2\sum_{i=2}^{\infty}\exp(-2i^{r/4})
\right)^{1/2},& \quad i=1 \\
\varepsilon \exp(-i^{r/4}), & \quad i\geq 2 \\
\end{array}
\right.
 \end{align}
 and $\bar v=\bar x$.
 Note that all the entries of $\bar x,\bar v$ are strictly positive and $\|\bar x\|^2=R.$

Suppose for a contradiction that there exist \(T>0\) and a local solution $x\in C^2([0,T];h^\infty)$ to the geodesic equation \eqref{eq:geodesic_radial_f_m}, which is written coordinate-wise,
  \begin{align}\label{eq:geodesic equation: coordinate wise}
        \ddot x_i= f'(\|x\|^2) \left(  -2 \langle x, \dot x) \dot x_i +\langle m\dot x, \dot x\rangle \frac{x_i}{m_i}\right).
    \end{align}
Since $f'(\|\bar x\|^2)=f'(R)>0$, and $\langle m\partial_t x(0), \partial_t x(0)\rangle=\langle m \bar x, \bar x\rangle>0$ by design, there is some small $T_0\in [0,T]$ for which
\begin{align}
f'(\|x(t)\|^2)\langle m\dot x(t),\dot x(t)\rangle \ge \tfrac12 f'(\|\bar x\|^2)\langle m\bar v,\bar v\rangle>0,\qquad t\in[0,T_0].
\end{align}

Let us now define
\begin{align}
I(t):=\int_0^tf'(\|x(s)\|_{\ell^2}^2)\langle x(s),\dot{x}(s)\rangle_{\ell^2}\,ds,
\end{align}

and $y:[0,T_0]\to \frak h^\infty$ by
\begin{align}
    y_i(t)=e^{I(t)}x_i(t).
\end{align}
Then, we have
\begin{align}
    \ddot y_i(t)
    &=\partial_t \left(\dot{x}_i(t)+I'(t)x_i(t))e^{I(t)}\right)\nonumber\\
    &=\left[\ddot{x}_i(t)+2I'(t)\dot{x}_i(t)+\left(I'(t)^2+I''(t)\right)x_i(t)\right]e^{I(t)},\\
    &=\left[(f'(\|x(t)\|^2)\langle m\dot{x}(t),\dot{x}(t)\rangle m_i^{-1}+(I'(t))^2+I''(t)\right]y_i(t).
\end{align}
In the last equality, we used $I'(t)=f'(\|x(t)\|^2)
\langle x(t),\dot{x}(t)\rangle$ and the component-wise geodesic equation \eqref{eq:geodesic equation: coordinate wise}.

Since \( I''\) is continuous on \([0,T_0]\) and hence bounded from below in this interval, there is some \(0<B<\infty\) such that $(I'(t))^2+I''(t)\geq -B$ for $ t\in[0,T_0]$.

It follows from the assumption that $m_i\leq C_m i^{-r}$ with some $C_m<\infty$,
\begin{align}
\ddot{y}_i(t) &\geq \left(\frac{f'(R)}{2C_m}\langle m\bar x,\bar x\rangle i^r-B\right)y_i(t).
\end{align}

For sufficiently large \(i\), we have
\begin{align}
    \left(\frac{f'(R)}{2C_m}\langle m\bar x,\bar x\rangle i^r-B\right)\geq \frac{f'(R)}{4C_m}\langle m\bar x,\bar x\rangle i^r,
\end{align}
and hence
\begin{align}
\ddot{y}_i(t) &\geq c^2i^r y_i(t),\quad c \coloneqq \sqrt{\frac{f'(R)}{4C_m}\langle m\bar x,\bar x\rangle},
\end{align}
 whenever \(y_i(t)>0\).

Compute 
\begin{align}
y_i(0)&=\bar x_i>0,\\
\dot{y}_i(0)&=\bar v_i+I'(0)\bar x_i=\bar x_i+f'(\|\bar x\|^2)\langle\bar x,\bar v\rangle\bar x_i=\bar x_i+f'(R)R\bar x_i>0.
\end{align}
It follows that $y_i$ cannot have a first zero for sufficiently large $i$. Otherwise, before such a zero, $\ddot y_i\ge c^2 i^r y_i>0$, so $\dot y_i$ and $y_i$ remain positive up to that zero, which is a contradiction.
We may therefore compare \(y_i(t)\) with the solution of
\begin{align}
\ddot z_i(t)=c^2i^r z_i(t), \qquad z_i(0)=\bar x_i, \qquad \dot z_i(0)=0.
\end{align}
This gives
\begin{align}
y_i(t) \geq \bar x_i\cosh\bigl(ci^{r/2}t\bigr)
>\epsilon  \exp(-i^{r/4})\cdot  \frac{1}{2}\exp(ci^{r/2}t)=\frac{\varepsilon}{2}\exp\bigl(ct\,i^{r/2}-i^{r/4}\bigr)>0
, \quad t\in[0,T_0]
\end{align}
for sufficiently large \(i\). Hence \(y_i\) has no zero in \([0,T_0]\), and the
comparison estimate holds on the whole interval.

For each fixed  $t\in(0,T_0]$, the value $\frac{\varepsilon}{2}\exp\bigl(ct\,i^{r/2}-i^{r/4}\bigr)$ is bounded away from zero, uniformly in large $i$.
Therefore, $y(t)\notin \ell^2$ and hence $x(t)=e^{-I(t)}y(t)\notin \ell^2$ as $I(t)$ is bounded for $t\in[0,T_0]$.  This contradicts the assumption that $x(t)\in \frak h^\infty\subset \ell^2$ for $t\in[0,T_0]$ and proves the non-existence of a local solution.
\end{proof}

\subsection{Breaking of the Hopf-Rinow Theorem}\label{sec:hopf-rinow}
On a finite-dimensional Riemannian manifold, the Hopf-Rinow theorem asserts the equivalence of the metric completeness and geodesic completeness, as well as
their implication for the existence of a shortest path between any two
points. As we saw in the previous section, metric completeness and geodesic completeness are not equivalent in our setting. 

In this subsection, we explain a situation where both metric and geodesic completeness hold, but no shortest path exists between certain pairs of points.

\begin{theorem}[No global minimizing paths]\label{th:breaking_of_Hopf_Rinow}
    Let $g$ be a Remannian metric on $\mathfrak{h}^s$ of the form \eqref{eq:metric:g}. Suppose that $g$ is not of finite escape, that $f$ is monotonically decreasing with $f\to-\infty$ as $\Vert x\Vert\to\infty$, and that $m_*\coloneqq\inf_i m_i>0$ while $m_j>m_*$ for all $j$. Then there is a pair of points which does not admit a length minimizing path between them.
\end{theorem}
Theorem \ref{th:breaking_of_Hopf_Rinow} holds, even if $(\frak h^s,g)$ is geodesically complete (Theorem \ref{th:geodesic_completeness}) or $(\frak h^s,\dist_g)$ is metrically complete (Theorem \ref{th:metric completeness}), thereby implying the breaking of the Hopf-Rinow theorem. Among $\mathfrak{h}^s$ with $s\in[0,\infty]$, the space $\mathfrak{h}^0=\ell^2$ is the only case where the resulting space is both metrically and geodesically complete, yet Theorem~\ref{th:breaking_of_Hopf_Rinow} applies. This is because, for $s>0$, the condition $\inf_i m_i<m_j$ for all $j$ forbids $g$ to be a strong metric, which is required for metric completeness.

Our approach to proving Theorem \ref{th:breaking_of_Hopf_Rinow} is inspired by \emph{Grossman's ellipsoid} \cite{grossman1965hilbert}. It is a  submanifold of $\ell^2$, given by
\begin{align}
\mathcal{E}=\{x\in \ell^2 \mid \, \sum_i \frac{x_i^2}{a_i^2}=1 \},
\end{align}
where \(a_1=1\), \(a_2>a_3>\cdots>1\) and \(\lim_{k\to\infty}a_k=1\). While $\dist(-e_1,e_1)=\pi$, no path joining $\pm e_1$ attains this distance. It is easy to show this using the fact that the ellipse $\mathcal E_k\coloneqq {\rm Span}\{e_1,e_k\}\cap\mathcal E$ for each $k>1$
is totally geodesic in $\mathcal E$.

However, our space $(\frak h^s,g)$ is more intricate. On Grossman's ellipsoid, fixing an axis $k$ reduces the problem to the ellipse $\mathcal E_k$, and the length of its arcs can be computed explicitly. In our setting, on the other hand, restricting the space to $\mathrm{Span}\{e_1,e_k\}$ does not single out a geodesic. The space of paths connecting $\pm e_1$ on each such plane remains infinite-dimensional.

Nevertheless, we may use the finite-dimensional Hopf--Rinow theorem to show the existence of a shortest path in each plane, although we do not know such a path or its length explicitly. We must also ensure that the straight path joining $\pm e_1$ is not shortest in any of these planes, which is shown in Lemma
\ref{lem:shorter path than line}. With these modifications, we are able to prove the breaking of the Hopf--Rinow theorem
(Theorem \ref{th:breaking_of_Hopf_Rinow}).

\begin{lemma}\label{lem:shorter path than line}
    Consider a Riemannian metric $g^n$ on $\R^2$ by $g_x^n(u,v)=e^{f(|x|^2)}(n_1 u_1v_1 +n_2 u_2 v_2)$ with a fixed pair of positive numbers $n=(n_1,n_2)$ and a monotonically decreasing smooth function $f$ s.t. $f\to -\infty$ at infinity. Now fix arbitrary $h>0$. Then there exists $R>0$ s.t. the straight line segment $\gamma_{0}^R$ connecting $(\pm R,0)$ is strictly longer than the half rectangular path $\gamma_h^R$ traveling from $(- R,0)$  to $(-R,h)$, then to $(R,h)$, and arrive at $(R,0)$. Moreover, $\gamma_h^R$ remains shorter than the straight line segment $\gamma_{0}^R$ with respect to the metric $g^{n'}$ defined by $n'=(n_1,n'_2)$ with $n'_2\leq n_2$. 
\end{lemma}

The idea behind this lemma is that, when the two end points $(\pm R,0)$ are close, the line segment ($h=0$) can be the shortest among all half rectangular paths ($h\geq 0$). But the half rectangular paths can become arbitrarily shorter if we may make $n_2$ arbitrarily small. But this would destroy the metric completeness (Theorem \ref{th:metric completeness}), so the Hopf-Rinow theorem would not be violated. Instead, we can make $R$ arbitrarily large, which has essentially the same effect as making $n_2$ arbitrarily small, while keeping $n_2$ unchanged, namely keeping $g$ unchanged.

\begin{proof}[Proof of Lemma \ref{lem:shorter path than line}]
For each $R>0$, the length of the half rectangular path connecting $(\pm R,0)$ is
\begin{align}
    L(\gamma_h^R)=2\sqrt{n_2}\int_0^he^{f(R^2+t^2)/2}dt+2\sqrt{n_1}\int_0^Re^{f(t^2+h^2)/2}dt.
\end{align}
In particular, the length of the straight line segment is
\begin{align}
    L(\gamma_0^R)=2\sqrt{n_1}\int_0^Re^{f(t^2)/2}dt.
\end{align}
Observe that $\gamma_h^R$ with $h>0$ has a vertical move which is not free, but the cost for the horizontal move is now cheaper as $f$ is assumed to be monotonically decreasing. We claim that the horizontal discount suppresses the vertical cost when the rectangle becomes wider ($R$ becomes larger), so that $\on{Len}(\gamma_h^R)<\on{Len}(\gamma_0^R)$. To see this, compute
\begin{align}
    L(\gamma_h^R)-L(\gamma_0^R)&=2\sqrt{n_2}\int_0^he^{f(R^2+t^2)/2}dt+2\sqrt{n_1}\int_0^R\left(e^{f(t^2+h^2)/2}-e^{f(t^2)/2}\right)dt\\
    &\eqqcolon V(R)+H(R),
\end{align}
where $V\geq0$ is the vertical cost and $H$ is the horizontal discount. Since $f$ is monotonically decreasing, the integrand of $H$ is non-positive, so $H$ is non-increasing in $R$. Moreover, there is some $R_1>0$ such that $H_1:=H(R_1)<0$ due to the assumption $f(r)\to-\infty$ as $r\to\infty$.
The same assumption implies that the integrand of $V$, $e^{f(R^2+t^2)/2}$, can become arbitrarily small as $R$ increases. Therefore, there is some $R_2>R_1$ such that $V(R)+H(R)\leq V(R)+H_1<0$ for any $R>R_2$, namely the straight line $\gamma_0^R$ is strictly longer than the half rectangular path $\gamma_h^R$.

Finally, the second claim of the lemma follows from the fact that $H$ is independent of $n_2$ and $V$ is increasing in $n_2$.
\end{proof}

Now we are ready to prove Theorem \ref{th:breaking_of_Hopf_Rinow}. 

\begin{proof}[Proof of Theorem~\ref{th:breaking_of_Hopf_Rinow}]
Since $m_*=\inf_i m_i$ is not attained, we have $\inf_{i\geq2}m_i=m_*$ and $m_j>m_*$ for all $j$. Hence we can take a subsequence $(i_k)_{k\geq2}$ of $\{2,3,\ldots\}$ such that $m_{i_k}$ is strictly decreasing in $k$ and converges to $m_*$.

Applying Lemma~\ref{lem:shorter path than line} with $n=(m_1,m_{i_2})$, we see that there is some $R>0$ such that, on the 2D plane $\on{Span}(e_1,e_{i_2})\subset\mathfrak{h}^s$, the straight line segment between $(\pm R,0)$ is not shortest among all the paths with the same endpoints. Hence, the straight line segment $\gamma^1$ connecting the points $x^\pm_R=(\pm R,0,\ldots)$ does not attain $\dist_g(x^+_R,x^-_R)$. We will show that in fact $\dist_g(x^+_R,x^-_R)$ is not attained by any curve.

For each $k\geq2$, we consider the 2D plane $\on{Span}(e_1,e_{i_k})\subset\mathfrak{h}^s$, identified with $\R^2$ via the coordinates $(y_1,y_2)\coloneqq(x_1,x_{i_k})$. The restriction of $g$ to this plane is the Riemannian metric
\begin{align}
    g_y^k(u,v)=e^{f(y_1^2+y_2^2)}(m_1u_1v_1+m_{i_k}u_2v_2)
\end{align}
as $g$ is diagonal. From the assumption that $g$ is not of finite escape, it follows that $(\R^2,g^k)$ is geodesically complete, which can be shown by the same argument as in the proof of Theorem~\ref{th:geodesic_completeness}. By the finite-dimensional Hopf--Rinow theorem, there is a shortest path $\bar\gamma_k$ connecting $(\pm R,0)$ in this plane. Note that $\bar\gamma_k$ is not the straight line segment between $x^\pm_R$ due to Lemma~\ref{lem:shorter path than line}.

Let $L^k\coloneqq\on{Len}(\bar\gamma_k)$ be the distance between $(\pm R,0)$ with respect to $g^k$, and let $L^1$ be the length of the straight line segment. Since $m_{i_k}$ is decreasing in $k$ and each $\bar\gamma_k$ involves a movement in the $e_{i_k}$ direction, we have
\begin{align}
    L^1>L^2>\ldots\geq\dist_g(x^+_R,x^-_R).
\end{align}
Since $m_{i_k}\to m_*$, $L^k$ converges to $L^*$, defined as the distance between $(\pm R,0)\in\R^2$ with respect to
\begin{align}\label{eq:metric g*}
    g_y^*(u,v)=e^{f(y_1^2+y_2^2)}(m_1u_1v_1+m_*u_2v_2).
\end{align}
Hence
\begin{align}\label{eq:L^*geq dist g}
    L^*\geq\dist_g(x^+_R,x^-_R).
\end{align}

We now show that, for any curve $\gamma$ joining $x^\pm_R$, we have $L(\gamma)>L^*$. 

If $\gamma$ lies on the $e_1$-axis,  we have $L(\gamma)\ge L^1>L^2>L^*$. We now consider a path $\gamma$ that does not lie entirely on the $e_1$-axis.  Decompose $\gamma(t)\coloneqq\gamma_1(t)e_1+z(t)$, where $\gamma_1(t)\in\R$ and the rest $z(t)\in e_1^\perp$, and let $\rho(t)=\Vert z(t)\Vert$. Then we have
\begin{align}
    L(\gamma)&=\int_0^1e^{f(\gamma_1(t)^2+\rho(t)^2)/2}\sqrt{m_1\dot\gamma_1(t)^2+\sum_{k=2}^\infty m_k\dot\gamma_k(t)^2}\,dt\\
    &>\int_0^1e^{f(\gamma_1(t)^2+\rho(t)^2)/2}\sqrt{m_1\dot\gamma_1(t)^2+m_*\dot\rho(t)^2}\,dt.
\end{align}
The above inequality follows from $m_k>m_*$ for any $k$ and $\sqrt{\sum_{k=2}^\infty\dot\gamma_k(t)^2}\geq\dot\rho(t)$, which can be verified using the Cauchy--Schwarz inequality. Note that the last expression is the length of the curve $c(t)=(\gamma_1(t),\rho(t))$ in $\R^2$ with respect to the metric $g^*$ \eqref{eq:metric g*}, which is never smaller than $L^*$. This shows $L(\gamma)>L^*$. Taking the infimum over $H^1_{x^-_R,x^+_R}([0,1],\mathfrak{h}^s)$, we obtain $\dist_g(x^-_R,x^+_R)\geq L^*$. Together with the inequality \eqref{eq:L^*geq dist g}, we have shown that $\dist_g(x^-_R,x^+_R)=L^*$, yet no path $\gamma$ attains $\dist_g(x^-_R,x^+_R)$.
\end{proof}

\section{Palais--Smale condition for kinetic energy}\label{sec:palais}
In this section we study the Palais--Smale condition, which is a compactness condition used for variational problems in  infinite-dimensions \cite{palais1963morse, palais1964generalized}. It guarantees the existence of a convergent subsequence for suitable sequences, preventing them from escaping to infinity. Thus, it typically ensures that a variational problem admits a limiting critical point.

Here we specifically study the Palais--Smale condition for the kinetic energies of paths in $\frak h^s$ whose critical points are geodesics.
\begin{definition}[Palais-Smale condition for functions of paths]\label{def:Palais-Smale}
Let $x,y$ be fixed points on $\frak h^s$ for $s\in[0,\infty)$ and $F$ be a Fr\'echet differentiable function on the space of paths $H^1_{x,y}([0,1], \frak h^s)$.
A sequence of paths $\{\gamma^n\}_{n=1}$  in $ H^1_{x,y}([0,1], \frak h^s)$ is a \emph{Palais-Smale sequence} if $\{F(\gamma^n)\}_n$ is bounded and
\begin{align}
    \|dF|_{\gamma^n}\|\coloneqq \sup_{\|\eta\|_{H^1_{0,0}([0,1],\frak h^s)}\leq 1} dF|_{\gamma^n}(\eta)\to 0.
\end{align}

We say that $F$ satisfies \emph{the Palais-Smale condition} if every Palais-Smale sequence has a  subsequence which converges in $H^1_{x,y}([0,1], \frak h^s)$. 
\end{definition}

\begin{theorem}[Energy function is Palais-Smale]\label{th:Palais-Smale}
Let $g$ be a metric of the form \eqref{eq:metric:g} on $\frak h^s$ with $s\in (0,\infty)$. Let $x,y\in \frak h^s$ and let $E$ be the energy function on $H^1_{x,y}([0,1], \frak h^s)$ defined using a metric $g$ (Definition \ref{def:length and energy}) as
   \begin{align*}
      E(\gamma)
      = \frac{1}{2}\int_0^1 g_{\gamma(t)}(\dot\gamma(t),\dot \gamma (t)) dt
      =\frac{1}{2}\int_0^1 e^{f(\| \gamma(t)\|^2)} \langle m\dot\gamma(t),\dot \gamma (t)\rangle dt.
   \end{align*} 
    
    Suppose that $g$ is a strong metric and is not of finite escape. Then $E$ satisfies the Palais--Smale condition. 
\end{theorem}

The following is a direct consequence:
\begin{corollary}
    Let $s\in(0,\infty)$, $x,y\in \frak h^s$, and let $g$ be a metric as assumed in Theorem \ref{th:Palais-Smale}. If a sequence of paths $\{\gamma^n\}_n\subset H^1_{x,y}([0,1], \frak h^s)$ satisfies $\sup_n E(\gamma^n)<\infty$ and $dE|_{\gamma_n}\to 0$, then $\{\gamma^n\}_n$ admits a subsequence which  converges to a geodesic on the Hilbert manifold $(\frak h^s,g)$. 
\end{corollary}

\begin{remark}
The assumption $s>0$ in Theorem~\ref{th:Palais-Smale} is essential. For instance, let $s=0$, $m_i=1+1/i$ and $f(r)=-\log(1+r)$. Then $g$ is a strong metric on $\ell^2$ that is not of finite escape, so $(\ell^2,\operatorname{dist}_g)$ is metrically complete by Theorem~\ref{th:metric completeness}, and the Hopf--Rinow theorem breaks (Theorem~\ref{th:breaking_of_Hopf_Rinow}). Let $x_R^\pm$ be the points given there. By Ekeland's variational principle \cite{ekeland1974variational}, $E$ admits a minimizing sequence in $H^1_{x_R^-,x_R^+}([0,1],\ell^2)$ with $dE\to 0$.
Suppose for a contradiction that $E$ satisfies the Palais--Smale condition. Then a subsequence would converge to a minimizer $\bar\gamma$ of $E$, and then $L(\bar\gamma)^2\le 2E(\bar\gamma)=\operatorname{dist}_g(x_R^-,x_R^+)^2$, contradicting Theorem~\ref{th:breaking_of_Hopf_Rinow}.
\end{remark}

To show Theorem \ref{th:Palais-Smale}, we first state and prove auxiliary results. 

\begin{lemma}\label{lem:Palis Smale sequence is l2 bounded}
    Let $x,y\in \frak h^s$ for $s\in [0,\infty)$ and let $\{\gamma^n\}_n\subset H^1_{x,y}([0,1], \frak h^s)$ be a sequence of paths such that $\sup_n E(\gamma^n)<\infty$.
    Suppose that $g$ is a metric on $\frak h^s$ such that  $\inf_i m_i>0$ and it is not of finite escape. Then $\{\gamma^n\}_n$ is bounded in $\ell^2$, that is, $\sup_{t,n}\|\gamma^n(t)\|<\infty$.

\end{lemma}

\begin{proof}
    Since $m_*=\inf_i m_i>0$ and $\sup_n E(\gamma^n)<C$ with some $C<\infty$ by assumption, we have for any $\gamma\in \{\gamma^n\}_n$ that
    \begin{align}\label{eq: l2 energy bound}
      \frac{1}{2}\int_0^1 e^{f(\| \gamma(t)\|^2)} \| \dot\gamma(t)\|^2 dt\leq  \frac{1}{2m_*}\int_0^1 e^{f(\| \gamma(t)\|^2)} \langle m\dot\gamma(t),\dot \gamma (t)\rangle dt<\frac{C}{m_*}.
    \end{align}

    Let $F_0$ be a function defined by $F_0(b)\coloneqq\int^b_0 e^{f(z^2)/2}dz$ as in the proof of Lemma \ref{lem: strong bounded sets}. Then using $\partial_t\|\gamma^n(t)\|\leq \|\dot\gamma^n(t)\|$, the Cauchy–Schwarz inequality, and the estimate \eqref{eq: l2 energy bound}, we obtain for any $t\in[0,1]$,
    \begin{align}
        F_0(\|\gamma^n(t)\|)-F_0(\|\gamma^n(0)\|)
        &=\int^t_0 \partial_{\tilde t}(F_0(\|\gamma^n(\tilde t)\|)\,d\tilde t
        =\int^t_0 e^{f(\|\gamma^n(\tilde t)\|^2)/2} \partial_t \|\gamma^n(\tilde t)\| \,d\tilde t\\
        &\leq \int^t_0 e^{f(\|\gamma^n(\tilde t)\|^2)/2}  \|\dot \gamma^n(\tilde t)\| \,d\tilde t
        \leq \left(\int^t_0 e^{f(\|\gamma^n(\tilde t)\|^2)}  \|\dot \gamma^n(\tilde t)\|^2 \,d\tilde t \right)^{1/2}\\
        &\leq \sqrt{\frac{2C}{m_*}}.
    \end{align}
    
    By the no finite escape assumption, $F_0:[0,\infty]\to[0,\infty]$ is bijective. Hence, it follows from $\gamma^n(0)=x$ for all $n$ and the assumption that  $\sup_n E(\gamma^n)<C$ with some $C<\infty$,
    \begin{align}
       \sup_{t,n} \|\gamma^n(t)\|\leq (F_0)^{-1}\left(F_0(\|x\|)+\sqrt{\frac{2C}{m_*}}\right)<\infty.
    \end{align} 
    
\end{proof}
Since $s>0$, the inclusion $\mathfrak h^s\hookrightarrow\ell^2$ is
compact~\cite{dominguez2011hilbert}, which is the content of the next lemma:
\begin{lemma}[{\cite[Section~2]{dominguez2011hilbert}}]\label{lem:Palais-Smale compact embedding}
    For $s\in(0,\infty)$, the Hilbert space $ (\frak h^s, \langle\cdot,\cdot\rangle_{\frak h^s})$  is compactly embedded in the Hilbert space $(\ell^2, \langle\cdot,\cdot \rangle_{\ell^2})$.
\end{lemma}

\begin{proof}
    The inclusion map $\iota:\frak h^s\to \ell^2$  is clearly continuous, and it is also compact, since it can be approximated by finite rank operators as follows.
Let $P_N$  be the truncation operator on $\ell^2$ by $P_N(x)=(x_1,\ldots, x_N,0,\ldots)$. 
 Then $\|\iota-P_N\circ \io\| \le 1/N^{s}$ since
 for each $x\in \frak h^s$ we have
    \begin{align}
        \|x-P_N(x)\|^2_{\ell^2}&=\sum_{i>N}x_i^2 
        = \sum_{i>N}\frac{i^{2s}}{i^{2s}}x_i^{2}
        \le \frac{1}{N^{2s}}\|x\|_{\frak h^s}^2.
    \qedhere\end{align}
   \end{proof}

\begin{lemma}\label{lem:convergences_of_cn}
   Let $x,y\in \frak h^s$ for $s\in (0,\infty)$ and let $\{\gamma^n\}_n\subset H^1_{x,y}([0,1], \frak h^s)$ be a sequence of paths such that $\sup_n E(\gamma^n)<\infty$. Suppose that $g$ is a strong metric and is not of finite escape.
  Then, $\{\gamma^n\}_n$ admits a subsequence $\{\gamma^{n_k}\}_k$, which converges weakly to some $\bar\gamma$ in $ H^1_{x,y}([0,1], \frak h^s)$ and converges to the same  $\bar\gamma$ in $ C^0_{x,y}([0,1], \ell^2)$ with $L^\infty$ norm in time.
\end{lemma}
\begin{proof}
We first show the existence of a subsequence weakly converging in $H^1_{x,y}([0,1], \frak h^s)$. 

First note that $\sup_{n,t}\|\gamma^n(t)\|<R$ for some $R<\infty$ thanks to Lemma \ref{lem:Palis Smale sequence is l2 bounded}. 
Therefore, we have for any $n$ that
\begin{align}
     \|\dot \gamma^n \|_{L^2([0,1],\frak h^s)}^2
     &= \int^1_0 \langle \dot \gamma^n,\dot \gamma^n\rangle_{\frak h^s} dt\\
     &\leq  \frac{1}{\min_{z\in[0,R]}e^{f(z^2)} \inf_i m_i/i^{2s} }\int^1_0 e^{f(\|\gamma^n\|^2)} \langle m\dot  \gamma^n,\dot \gamma^n\rangle dt,\\
    &=\frac{2}{\min_{z\in[0,R]}e^{f(z^2)} \inf_i m_i/i^{2s} }E(\gamma^n)
\end{align}
which is bounded uniformly in $n$, since $\inf_i m_i/i^{2s}>0$ due to the assumptions that $g$ is a strong metric and $\sup_n E(\gamma^n)<C$ for some $C<\infty$. 

We also have for any $t\in[0,1]$
\begin{align}
    \|\gamma^n(t)\|_{\mathfrak h^s}\le\|x\|_{\mathfrak h^s}+ \|\dot\gamma^n\|_{L^2([0,1],\mathfrak h^s)}
\end{align}
using the fundamental theorem of calculus and the Cauchy-Schwarz inequality. It follows that $\sup_{n,t}\|\gamma^n(t)\|_{\mathfrak h^s}<\infty$, and in particular $\|\gamma^n\|_{L^2([0,1],\mathfrak h^s)}$ is bounded uniformly in $n$.

Combining uniform bounds for  $  \|\gamma^n \|_{L^2([0,1],\frak h^s)}$ and $  \|\dot \gamma^n \|_{L^2([0,1],\frak h^s)}$, we obtain a uniform bound 
$\sup_n \|\gamma^n\|_{H^1_{x,y}([0,1],\frak h^s)}< \infty$. 
Since $\{\gamma^n\}_n$ is bounded in the Hilbert space $H^1([0,1],\mathfrak h^s)$, the Banach–Alaoglu theorem implies the existence of a subsequence $\{\gamma^{n_k}\}_k$ which converges weakly  to some $\bar\gamma$ in the Hilbert space $H^1([0,1],\mathfrak h^s)$. Since $H^1_{x,y}([0,1],\mathfrak h^s)$ is a closed affine subspace of $H^1([0,1],\mathfrak h^s)$ (Definition \ref{H1xy space}), it is weakly closed, so $\bar\gamma\in H^1_{x,y}([0,1],\mathfrak h^s)$.

We now prove that there is a subsequence of $\{\gamma^{n_k}\}_k$ strongly convergent in $ C^0_{x,y}([0,1], \ell^2)$. First, Lemma \ref{lem:Palais-Smale compact embedding} implies that for each $t\in[0,1]$, the set $\{\gamma^{n_k}(t)\}_k\subset \frak h^s$, which is bounded in $\frak h^s$, is relatively compact in $\ell^2$.

We then show the equicontinuity of $\{\gamma^{n_k}\}_k$ in $C^0([0,1],\ell^2)$.  For each $t,\tilde t\in[0,1]$ with $t\leq \tilde t$, the Cauchy-Schwarz inequality gives
\begin{align}
 \|\gamma^{n_k}(t)-\gamma^{n_k}(\tilde t) \|
 &\leq \int^{\tilde t}_t 1\cdot \|\dot \gamma^{n_k}(\tau) \| d\tau
 \leq |t-\tilde t|^{1/2} \left| \int^{\tilde t}_t \|\dot\gamma^{n_k}(\tau)\|^2 d\tau  \right|^{1/2}\\
 &\leq |t-\tilde t|^{1/2}   \|\dot \gamma^{n_k} \|_{L^2([0,1],\ell^2)} 
 \leq |t-\tilde t|^{1/2}   \|\dot \gamma^{n_k} \|_{L^2([0,1],\frak h^s)}.  
\end{align}
The equicontinuity follows from the already established uniform bound of $ \|\dot \gamma^{n_k} \|_{L^2([0,1],\frak h^s)}$.

Thanks to the compactness of $\{\gamma^{n_k}(t)\}_k$ for each $t$ and the equicontinuity,   the Arzel\`a–Ascoli theorem implies the existence of a  subsequence which strongly converges to some $\tilde\gamma$ in $C^0_{x,y}([0,1],\ell^2)$.
Since this is a subsequence of the weakly convergent one, it still
converges weakly to some $\bar\gamma$ in $H^1([0,1],\mathfrak h^s)$.

It remains to show that $\tilde\gamma=\bar\gamma$. 
For any $\gamma\in H^1([0,1],\mathfrak h^s)$ and $t,\tau\in[0,1]$, we have using the fundamental theorem of calculus that,
\begin{align}
    \|\gamma(t)\|_{\mathfrak h^s}
    &\le\|\gamma(\tau)\|_{\mathfrak h^s}+\int_0^1\|\dot\gamma\|_{\mathfrak h^s}.
\end{align}
Integrating over $\tau\in[0,1]$ and using $\int_0^1\|\gamma(\tau)\|_{\mathfrak h^s}d\tau\le\|\gamma\|_{L^2([0,1],\mathfrak h^s)}$ via the Cauchy–Schwarz inequality, we obtain
\begin{align}
    \|\gamma(t)\|_{\mathfrak h^s}\le\|\gamma\|_{L^2([0,1],\mathfrak h^s)}+\|\dot\gamma\|_{L^2([0,1],\mathfrak h^s)}\le\sqrt2\,\|\gamma\|_{H^1([0,1],\mathfrak h^s)}.
\end{align}
Therefore the map $\gamma\mapsto\gamma(t)$ from $H^1([0,1],\mathfrak h^s)$ to $\mathfrak h^s$ is bounded. Since the inclusion $\mathfrak h^s\hookrightarrow\ell^2$ is also bounded,  $\gamma\mapsto\gamma(t)\in\ell^2$ is a bounded linear map, and hence maps weakly convergent sequences to weakly convergent sequences. This gives $\gamma^{n_k}(t)\rightharpoonup\bar\gamma(t)$ weakly in $\ell^2$. On the other hand, since $\gamma^{n_k}\to\tilde\gamma$ in $C^0([0,1],\ell^2)$, we have $\gamma^{n_k}(t)\to\tilde\gamma(t)$ in $\ell^2$ for every $t$, and hence also converges weakly. By the uniqueness of weak limits, $\bar\gamma(t)=\tilde\gamma(t)$. Since $t$ was arbitrary, this proves $\tilde\gamma=\bar\gamma$.
\end{proof}

We are now ready to prove the main result of this section.
\begin{proof}[Proof of Theorem \ref{th:Palais-Smale}]
    Let $\{\gamma^n\}_n$ be any Palais-Smale sequence for $E$. We show that $\{\gamma^n\}_n$ has a convergent subsequence in $H^1_{x,y}([0,1], \frak h^s)$. Thanks to Lemma \ref{lem:convergences_of_cn}, we can take a subsequence, which converges weakly in $ H^1_{x,y}([0,1],  \frak h^s)$ and converges in $ C^0_{x,y}([0,1], \ell^2)$. For notational simplicity, we still denote the subsequence by $\gamma^n$ and its limit by $\bar \gamma$. 

    Define a sequence $\{\eta^n\}_n\subset H^1_{0,0}([0,1],\frak h^s)$ by  $\eta^n=\bar \gamma-\gamma^n$. As in the computation \eqref{eq:firstvarentemp} in the proof of Proposition \ref{prop:firstvaren}, we have 
    \begin{align}
        dE|_{\gamma^n}(\eta^n)
        &=\frac{d}{d\epsilon}\Big|_{\epsilon=0} E(\gamma^n+\epsilon\eta^n)\nonumber\\
        &= \frac{d}{d\epsilon}\Big|_{\epsilon=0} \frac{1}{2}\int^1_0 g_{\gamma^n+\epsilon \eta^n}(\dot \gamma^n+\epsilon\dot \eta^n, \dot \gamma^n+\epsilon\dot \eta^n)dt\nonumber\\
        &=\int^1_0  f'(\|\gamma^n\|^2) \langle \gamma^n, \eta^n\rangle  g_{\gamma^n}(\dot \gamma^n, \dot \gamma^n) +  g_{\gamma^n}(\dot \gamma^n, \dot \eta^n) dt\label{eq:two_terms_in_dE}.
    \end{align}
    
The first term of \eqref{eq:two_terms_in_dE} tends to zero as $n\to \infty$  since $\gamma^n$ converges to $\bar \gamma$ in $C^0([0,1],\ell^2)$ due to Lemma \ref{lem:convergences_of_cn}, and hence $\eta^n$ converges to $0$ in $C^0_{0,0}([0,1],\ell^2)$. Note that $dE|_{\gamma^n}(\eta^n)\to0$ since $\{\gamma^n\}_n$ is a Palais–Smale sequence and $\{\eta^n\}_n$ is bounded in $H^1_{0,0}([0,1],\mathfrak h^s)$ as $\gamma^n\rightharpoonup\bar\gamma$.

Hence the second term also converges,
\begin{align}
    \int^1_0 g_{\gamma^n}(\dot \gamma^n, \dot \eta^n) dt\to 0 \text{ as } n\to \infty.\label{eq:convergence of second term}
\end{align}

Using these facts, we now show that $\dot \eta^n\to 0$ in $L^2([0,1], \frak h^s)$.
First compute using $\dot \eta^n= \dot{\bar\gamma} - \dot \gamma^n$ that, 
\begin{align*}
 \int^1_0 g_{\gamma^n}(\dot \eta^n, \dot \eta^n) dt
&= \int^1_0 g_{\gamma^n}(\dot{\bar\gamma}, \dot \eta^n) dt -  \int^1_0 g_{\gamma^n}( \dot \gamma^n, \dot \eta^n) dt.
\end{align*}
The second term converges to zero due to \eqref{eq:convergence of second term}. We then compute the first term,
\begin{align*}
 \int^1_0 g_{\gamma^n}(\dot{\bar\gamma}, \dot \eta^n) dt
&= \int^1_0 e^{f(\|\gamma^n\|^2)} \langle m\dot{\bar\gamma}, \dot \eta^n\rangle dt \\
& = \int^1_0 e^{f(\|\bar \gamma\|^2)} \langle m\dot{\bar\gamma}, \dot \eta^n\rangle dt + \int^1_0 \left( e^{f(\|\gamma^n\|^2)}-e^{f(\|\bar \gamma\|^2)} \right) \langle m\dot{\bar\gamma}, \dot \eta^n\rangle dt.
\end{align*}
The first term converges to zero since $\gamma^n \rightharpoonup \bar \gamma$  in $H^1_{x,y}([0,1],\frak h^s)$ and hence $\dot \eta^n \rightharpoonup 0$  in $L^2([0,1],\frak h^s)$. The second term also tends to zero as $e^{f(\|\gamma^n\|^2)} \to e^{f(\|\bar \gamma\|^2)}$ uniformly in $t$ and $\dot \eta^n$ is  bounded in $L^2([0,1],\frak h^s)$. Thus, we have shown
\begin{align*}
 \int^1_0 g_{\gamma^n}(\dot \eta^n, \dot \eta^n) dt\to 0.
\end{align*}
Hence we have,
\begin{align*}
    \|\dot\eta^n\|_{L^2([0,1],\mathfrak h^s)}^2
    =\int^1_0    \langle \dot \eta^n, \dot \eta^n \rangle_{\frak h^s} dt
    \leq\frac{1}{c_m}\int^1_0 \langle m\dot \eta^n, \dot\eta^n \rangle dt
    \leq \frac{1}{c_mC} \int^1_0 g_{\gamma^n}(\dot \eta^n, \dot \eta^n) dt\to 0.
\end{align*}
Here $c_m\coloneqq\inf_i\frac{m_i}{i^{2s}}>0$ since $g$ is a strong metric, and $C\coloneqq\min_{z\in[0,\sup_{n,t}\|\gamma^n(t)\|]}e^{f(z^2)}>0$, where the supremum is finite by Lemma \ref{lem:Palis Smale sequence is l2 bounded}.

Since $\eta^n(0)=0$, we have 
\begin{align}
    \|\eta^n(t)\|_{\mathfrak h^s}\le\int_0^t\|\dot\eta^n(\tau)\|_{\mathfrak h^s}d\tau\le\sqrt t\,\|\dot\eta^n\|_{L^2([0,1],\mathfrak h^s)}\le\|\dot\eta^n\|_{L^2([0,1],\mathfrak h^s)}
\end{align}
for all $t$, and hence
\begin{align}
    \|\eta^n\|_{H^1}^2=\|\eta^n\|_{L^2([0,1],\mathfrak h^s)}^2+\|\dot\eta^n\|_{L^2([0,1],\mathfrak h^s)}^2\le2\|\dot\eta^n\|_{L^2([0,1],\mathfrak h^s)}^2\to0.
\end{align}
Therefore we have a strong convergence $\eta^n \to 0$, and hence $\gamma^n\to \bar \gamma$  in $H^1_{x,y}([0,1],\frak h^s)$. This shows that the energy functional $E$ satisfies the Palais-Smale condition.
\end{proof}


\end{document}